\documentclass[reqno]{amsart}
\usepackage[margin=1in]{geometry}
\usepackage[expansion=false]{microtype}
\usepackage{amsmath,amssymb,amsthm,mathtools}
\usepackage[dvipsnames]{xcolor}
\usepackage{tocvsec2}
\usepackage{tikz-cd}
\usepackage[hidelinks]{hyperref}
\newcommand{\kk}{\Bbbk}
\newcommand{\ZZ}{\mathbb{Z}}
\newcommand{\QQ}{\mathbb{Q}}
\newcommand{\FF}{\mathbb{F}}
\newcommand{\cA}{\mathcal{A}}
\newcommand{\cC}{\mathcal{C}}
\newcommand{\fp}{\mathfrak{p}}
\newcommand{\fq}{\mathfrak{q}}
\newcommand{\fm}{\mathfrak{m}}
\newcommand{\fc}{\mathfrak{c}}
\newcommand{\fP}{\mathfrak{P}}
\newcommand{\lc}{\operatorname{lc}}
\newcommand{\gr}{\operatorname{gr}}
\newcommand{\Out}{\operatorname{OutDer}}
\DeclareMathOperator{\id}{id}
\DeclareMathOperator{\rk}{rk}
\DeclareMathOperator{\GL}{GL}
\DeclareMathOperator{\Spec}{Spec}
\DeclareMathOperator{\Frac}{Frac}
\DeclareMathOperator{\Der}{Der}
\DeclareMathOperator{\Inn}{Inn}
\DeclareMathOperator{\Br}{Br}
\DeclareMathOperator{\End}{End}
\DeclareMathOperator{\Tr}{Tr}
\DeclareMathOperator{\trd}{trd}
\DeclareMathOperator{\Cl}{Cl}
\DeclareMathOperator{\Aut}{Aut}
\DeclareMathOperator{\disc}{disc}

\theoremstyle{plain}
\newtheorem{introtheorem}{Theorem}

\newtheorem{proposition}{Proposition}[section]
\newtheorem{lemma}[proposition]{Lemma}
\newtheorem{corollary}[proposition]{Corollary}
\theoremstyle{definition}
\newtheorem{definition}[proposition]{Definition}
\newtheorem{example}[proposition]{Example}
\theoremstyle{remark}
\newtheorem{remark}[proposition]{Remark}
\numberwithin{equation}{section}

\title[Section ideals and ramification]{Section ideals and ramification of Ore extensions}
\author{Yassine Ait Mohamed}
\address{D\'epartement de math\'ematiques, Universit\'e de Sherbrooke, 2500 Bd de l'Universit\'e, Sherbrooke, QC, J1K 2R1, Canada}
\email{yassine.ait.mohamed@usherbrooke.ca}
\urladdr{https://orcid.org/0009-0002-2245-4217}

\begin{document}
\begin{abstract}
We introduce the section ideal of an Ore extension of a commutative ring whose fixed ideal contains a regular element, and characterize it as the saturation of the commutator ideal. Over a Krull domain, it is principal on either side exactly when the class of the polar divisor vanishes, and under compatible gradings it obstructs graded simplicity. For a family of iterated quantized Weyl algebras at a root of unity, we show that the central powers of certain normal elements, which generate the section ideals for nonzero parameters over a domain, cut out the non-Azumaya locus, and for nonzero parameters over a domain we determine the generic Brauer class and its ramification. Over a smooth integral base with invertible parameters, the Poisson structure induced on the center by the deformation is relatively logarithmic symplectic, and the Brauer class and the symplectic form are images of a common element of Milnor $K$-theory, which depends on the deformation and not only on the algebra. We determine the semisimple quotient of every geometric central fiber, and show that the Poisson rank determines neither the dimensions nor the number of its simple modules. Finally, in positive characteristic, we identify the Azumaya locus of a differential polynomial ring defined by a nonzero restricted derivation of a finitely generated domain as the nonvanishing locus of the derivation.
\end{abstract}
\maketitle

\section{Introduction}

When a quantized algebra is specialized at a root of unity, it often becomes finite over its center, and the deformation in $q$ induces a Poisson bracket on this center \cite{Hayashi,DCK}. Brown and Gordon formalized this situation through Poisson orders, and showed that the fibers over maximal ideals in the same symplectic core are isomorphic \cite{BG}. Quantized Weyl algebras are the basic examples. Their centers and discriminants were computed by Chan, Young and Zhang \cite{CYZ} and by Levitt and Yakimov \cite{LevittYakimov}, who also determined the Poisson prime elements of the center. Their Azumaya loci were determined by Brown and Yakimov \cite{BY} and by Bera and Mukherjee \cite{BM}, and their simple modules were classified in rank one by Jordan \cite{Jordan95} and Bavula \cite{Bavula97,Bavula23}, and in rank two by Mukherjee and Bera \cite{MBrank2}.

In the simplest case, let $\kk$ be a field and $q\in\kk^\times$ with $q\neq1$, and consider the quantized Weyl algebra with relation $tx-qxt=q-1$. The element $w=1+xt$ is normal: $wx=qxw$ and $tw=qwt$. When $q$ is a primitive $\ell$-th root of unity, the algebra is free of rank $\ell^2$ over its center $\kk[x^\ell,t^\ell]$, and the central element $w^\ell$ vanishes exactly where the algebra fails to be Azumaya. The element $w$ has a simple origin. Over $\kk(x)$, the variable $s=t+x^{-1}$ satisfies $sx=qxs$, and $w=xs$ generates the kernel of the homomorphism to $\kk(x)$ which is the identity on $\kk[x]$ and sends $t$ to $-x^{-1}$. Such a kernel exists in every Ore extension of a commutative domain by a nontrivial automorphism, and we call it the section ideal.

Let $R$ be a commutative ring, $\sigma$ an automorphism of $R$ and $\delta$ a $\sigma$-derivation, that is, an additive map with $\delta(ab)=\sigma(a)\delta(b)+\delta(a)b$. The Ore extension $A=R[t;\sigma,\delta]$ is free as a left $R$-module on $1,t,t^2,\ldots$, with $tr=\sigma(r)t+\delta(r)$ \cite{Ore33}. If $R$ is a domain with fraction field $K$ and $\sigma\neq\id$, there is a unique $u\in K$ with $\delta=u(\id-\sigma)$, the substitution $s=t-u$ identifies $K[t;\sigma,\delta]$ with $K[s;\sigma]$, and $sK[s;\sigma]\cap A$ is a nonzero proper ideal of $A$. This is the argument behind the non-simplicity theorem of \"Oinert, Richter and Silvestrov \cite[Theorem 4.4]{ORS}. The argument produces the ideal but says little about it. It does not tell whether the ideal can be recognized inside $A$ without passing to $K$, what generates it, when it is principal, or how it behaves with respect to gradings and to the center. For an explicit Ore extension of the quadric cone $\kk[a,b,c]/(ac-b^2)$, the ideal is generated by two elements on each side and by no single element, and the obstruction is the nonzero class in the divisor class group (Example \ref{YAMejT3v}).

As a left module over $R$, the section ideal is the ideal of polynomial relations satisfied by $u$, whose commutative theory is that of anti-integral elements, developed for noetherian domains by Oda and Yoshida \cite{OY88} and by Oda, Sato and Yoshida \cite{OSY93}. What depends on $\sigma$ is its multiplicative structure inside $A$. When $A$ is finite over its center, the example of $w$ suggests that this structure also controls the ramification of $A$ over its center. More precisely:
\begin{enumerate}
\item Can the section ideal be characterized intrinsically in terms of the ring extension $R\subseteq A$, when is it generated in degree one or principal, and does it obstruct graded simplicity?
\item When $A$ is finite over its center, how are the central powers of normal generators of section ideals related to the Azumaya locus and to the ramification of the generic Brauer class?
\item When $A$ is the specialization of a deformation, how are the logarithmic residues of the induced Poisson structure related to the Brauer residues, and to what extent does the Poisson rank determine the simple modules of the central fibers?
\item When $\sigma=\id$, what governs the Azumaya locus of a differential polynomial ring in positive characteristic?
\end{enumerate}
The goal of this paper is to address these four questions. We answer the first whenever the fixed ideal of $\sigma$ contains a regular element, and the fourth for finitely generated domains with a restricted derivation. We answer the second and third for a family of iterated quantized Weyl algebras, in which the Azumaya locus and the central fibers are described over an arbitrary commutative base, the Brauer class over a domain with nonzero parameters, and the comparison of residues over a smooth integral base with invertible parameters.

The interest of quantized Weyl algebras for these questions is that the center, the Brauer class and the Poisson bracket can be computed explicitly. Since fibers over a symplectic core are isomorphic, one might expect the Poisson rank to determine the simple modules of the central fibers. We show that it determines neither their dimensions nor their number. The family depends on an integral skew-symmetric matrix $C$ of commutation exponents. The algebra and its Brauer class see $C$ only modulo $\ell$, whereas the Poisson bracket sees its image in the ground field. The generic Brauer class and the logarithmic symplectic form nevertheless come from one element of Milnor $K$-theory, which depends on $C$ itself.

We now explain the results, beginning with section ideals. For the first question, $R$ need not be a domain. Let the \emph{fixed ideal} $I_\sigma$ be generated by the elements $r-\sigma(r)$, and assume that it contains a regular element. Then $\delta=u(\id-\sigma)$ for a unique $u$ in the total ring of fractions $Q(R)$. For factorial $\mathbb{C}$-algebras, the resulting description of the module of $\sigma$-derivations is due to Hartwig, Larsson and Silvestrov \cite[Theorem 2]{HLS}. The \emph{section ideal} $J_\delta$ is the kernel of the homomorphism $A\to Q(R)$ which is the identity on $R$ and sends $t$ to $u$. Over a domain it is the ideal above, and $A/J_\delta$ is the coordinate ring of the closure of the graph of $u$, viewed as a rational section of the trivial line bundle over $\Spec R$ with fiber coordinate $t$. The \emph{commutator ideal} of $A$ is the ideal generated by all commutators. For $n\geq1$ let $\Lambda_n(u)$ be the ideal of $a\in R$ with $au^n\in R+Ru+\cdots+Ru^{n-1}$, and put $L_u=\Lambda_1(u)$. Following \cite{OSY93}, $u$ is \emph{anti-integral} if the kernel of the evaluation $R[T]\to Q(R)$, $T\mapsto u$, is generated by the polynomials $aT-au$ with $a\in L_u$. For a Krull domain $R$, we write $\Cl(R)$ for its divisor class group, and the \emph{polar divisor} of $u$ is the divisor of its poles. On the graded side, we showed in \cite{AMore} that, over a graded simple coefficient ring, $A$ is graded simple if and only if it has no monic homogeneous normal element of positive degree.

\begin{introtheorem}[Section ideals]\label{YAMp3mgK}
Let $A=R[t;\sigma,\delta]$, where $I_\sigma$ contains a regular element.
\begin{enumerate}
\item $J_\delta$ is the set of $f\in A$ such that $sf$ lies in the commutator ideal of $A$ for some regular $s\in R$. It is the unique ideal $P$ of $A$ such that $A/P$ is commutative, $P\cap R=0$ and regular elements of $R$ are non-zero-divisors on $A/P$.
\item For $n\geq1$, the leading coefficients of the elements of $J_\delta$ of degree $n$, together with $0$, form the ideal $\Lambda_n(u)$. The ideal $J_\delta$ is generated as a right ideal by its elements of degree one if and only if $u$ is anti-integral, and this holds for every $u$ when $R$ is an integrally closed domain.
\item Suppose that $R$ is a Krull domain and $\sigma\neq\id$. Then $J_\delta$ is principal as a left ideal if and only if it is principal as a right ideal, if and only if the polar divisor of $u$ has trivial class in $\Cl(R)$. In this case $J_\delta=Ay=yA$ for a normal element $y$ of degree one.
\item Suppose that $R$ is graded by an abelian group, that $\sigma$ preserves degrees and that $\delta$ is homogeneous, and grade $A$ with $t$ in the degree of $\delta$. If $I_\sigma$ contains a homogeneous regular element, then $J_\delta$ is homogeneous. In particular $A$ is not graded simple.
\end{enumerate}
\end{introtheorem}

Part (1) identifies $J_\delta$ with the saturation of the commutator ideal with respect to the regular elements of $R$, so that $J_\delta$ depends only on the ring extension $R\subseteq A$. The proof rests on the congruence $ct\equiv cu$ modulo the commutator ideal, where $c$ is a regular element of $I_\sigma$ and $cu\in R$. Part (2) translates anti-integrality through the isomorphism of left $R$-modules $A\cong R[T]$, $t^i\mapsto T^i$. For noetherian Krull domains, the last assertion of (2) follows from \cite[Theorems 1.12, 1.13]{OSY93}, and for noetherian domains the equivalence between integral closedness and the anti-integrality of all elements of the fraction field can be derived from \cite[Lemmas 1.2, 1.3]{OY88} and \cite[Remark 1.6]{OSY93}. We prove this equivalence without noetherian hypothesis. Over the cusp $\kk[x^2,x^3]$, generation in degree one fails and $A/J_\delta$ is the normalization $\kk[x]$ (Example \ref{YAMReVSg}). For noetherian domains, the commutative counterpart of part (3) is \cite[Proposition 1.3]{OSY93}, which relates the principality of the ideal of relations of $u$ to that of $L_u$. Part (3) adds the equivalence of left and right principality in $A$ and a generator $y=a(t-u)$, with $L_u=aR$ and $yr=\sigma(r)y$ for $r\in R$. Part (4) complements \cite{AMore}: over a graded commutative domain, with $\sigma\neq\id$ preserving degrees and $\delta$ homogeneous, graded simplicity always fails, and the obstruction is the homogeneous ideal $J_\delta$, whose generator need not be monic and need not exist (Example \ref{YAMejT3v}).

We next turn to the second question. The normal generator of part (3) connects the section ideal with the center: if $\sigma$ has finite order $m$, then $y^m$ is central in $A$ (Remark \ref{YAMq8Lr2}). Suppose that $R$ is a domain, and put $F=K^\sigma$. The element $z=s^m$ is central in $K[s;\sigma]$, and the ring of fractions of $A$ is the cyclic algebra $(K(z)/F(z),\sigma,z)$, as is classical in substance \cite{Jacobson}. Its class has period $m$, and it ramifies along $z=0$ when $m$ is invertible in $F$. After inverting invariant elements so that $\sigma$ acts freely, the localization of $A$ is a skew polynomial ring in $s$, and it is Azumaya, in the sense of Azumaya \cite{Azumaya51} and Auslander--Goldman \cite{AG}, exactly away from $z=0$. In the rank-one quantized Weyl algebra at a primitive $\ell$-th root of unity, $s=x^{-1}w$ and $z$ is a unit multiple of $x^{-\ell}w^\ell$. The skew polynomial presentation describes the algebra over the open set $x^\ell\neq0$, but not its integral structure along the complement, where $\sigma$ has fixed points. The normal element $w$ and its central power $w^\ell$ are defined over the whole center, and we work with them instead.

We consider the following family. Let $\ell\geq2$, let $\kk$ be a field containing a primitive $\ell$-th root of unity $\zeta$, let $B$ be a commutative $\kk$-algebra, let $h_1,\ldots,h_n\in B$, and let $C=(c_{ij})\in M_n(\ZZ)$ be skew-symmetric. Let $A_B(\zeta)$ be the $B$-algebra generated by $x_1,t_1,\ldots,x_n,t_n$ with relations
\begin{align*}
t_ix_i-\zeta x_it_i&=(\zeta-1)h_i,\\
x_ix_j=\zeta^{c_{ij}}x_jx_i,\qquad t_it_j&=\zeta^{c_{ij}}t_jt_i,\qquad x_it_j=\zeta^{-c_{ij}}t_jx_i\qquad(i\neq j).
\end{align*}
It is an iterated Ore extension of $B$. When $B$ is a domain and $h_i\neq0$, the $i$-th pair of generators forms an Ore extension of $B[x_i]$ with $u=-h_i/x_i$, and its section ideal is generated on either side by the normal element $w_i=h_i+x_it_i$ (Example \ref{YAM4UqTS}). For arbitrary $B$ and $h_i$ the element $w_i$ is still normal, but it need not generate the section ideal, which is generated by $t_i$ when $h_i=0$. Put $U_i=x_i^\ell$, $V_i=t_i^\ell$ and $H_i=h_i^\ell-(-1)^\ell U_iV_i$. For units $a,b$ of a commutative $\kk$-algebra, the symbol algebra $(a,b)_\zeta$ is generated by $X,W$ with $X^\ell=a$, $W^\ell=b$ and $WX=\zeta XW$.

\begin{introtheorem}[Quantized Weyl algebras at roots of unity]\label{YAM7Mpzm}
Let $A=A_B(\zeta)$.
\begin{enumerate}
\item The center of $A$ is the polynomial ring $Z=B[U_1,V_1,\ldots,U_n,V_n]$, the algebra $A$ is free of rank $\ell^{2n}$ over $Z$, and $w_i^\ell=H_i$.
\item Let $Z_H=Z[(H_1\cdots H_n)^{-1}]$. The localization $Z_H\otimes_ZA$ is the tensor product over $Z_H$ of $n$ pairwise commuting rank-one algebras, generated by elements $X_i,T_i$ with $T_iX_i-\zeta X_iT_i=(\zeta-1)h_i$, $X_iT_i=x_it_i$, $X_i^\ell=U_i\prod_{j>i}H_j^{-c_{ij}}$ and $T_i^\ell=V_i\prod_{j>i}H_j^{c_{ij}}$.
\item The Azumaya locus of $A$ is the complement of $V(H_1\cdots H_n)$ in $\Spec Z$.
\item If $B$ is a domain and the $h_i$ are nonzero, then $A\otimes_Z\Frac Z$ is a division algebra of index $\ell^n$ and period $\ell$, with class
\begin{align*}
\sum_{i=1}^n\Bigl[\Bigl(U_i\prod_{j>i}H_j^{-c_{ij}},\,H_i\Bigr)_\zeta\Bigr],
\end{align*}
and its residue along each divisor $V(H_i)$ has order $\ell$.
\item The discriminant of $A$ over $Z$ with respect to $\ell^{-n}\Tr_{A/Z}$, where $\Tr_{A/Z}$ is the trace of the regular representation, is $\prod_iH_i^{\ell^{2n-1}(\ell-1)}$, up to a nonzero scalar in $\kk$. This normalized trace is the reduced trace on the Azumaya locus.
\end{enumerate}
\end{introtheorem}

By (1) and (3), the central elements $H_i=w_i^\ell$ cut out the non-Azumaya locus for every base $B$ and all $h_i$. When $B$ is a domain and the $h_i$ are nonzero, part (4) shows that the generic Brauer class ramifies along each divisor $V(H_i)$. It is unramified at the other height-one primes $\fp$ of $Z$ with $Z_\fp$ a discrete valuation ring (Proposition \ref{YAMNANKG}), and nothing is claimed at height-one primes of another kind, which may occur when $B$ is not normal. The coincidence of ramification and non-Azumaya locus is special to the family: an order in $M_2(\kk[x])$ can fail to be Azumaya at a point although its generic class is trivial (Section \ref{YAMp7eC6}). The proof of (2) replaces $x_i$ and $t_i$ by their products with monomials in the invertible elements $w_j$, which removes the cross relations over $Z_H$. When $B=\kk$ is algebraically closed and the $h_i$ are nonzero constants, $A$ is, after rescaling the generators, the alternative quantized Weyl algebra of Akhavizadegan and Jordan \cite[Section 1.5]{AJ96} with all diagonal parameters equal to $\zeta$ and all cross parameters powers of $\zeta$. In this case the description of the center in (1) and part (3) are contained in \cite[Theorem 7.10]{BM}, in arbitrary characteristic, part (5) follows from \cite[Theorem 6.2(a)]{BY}, and part (3) also follows from \cite[Theorem 6.2(b)]{BY} when $\operatorname{char}\kk=0$ or $\operatorname{char}\kk>\ell^{2n}$. For $n=1$, the center and the discriminant with respect to the regular trace are in \cite[Section 2]{CYZ}, over an arbitrary commutative domain, and for $B=\kk$ the generic algebra in (4) agrees with the cyclic algebra of Bavula \cite[Corollary 5.16(1)]{Bavula23}. Over a domain $B$, the description of the center in (1) also follows from \cite[Proposition 6.1]{CYZ}. Part (2) is an explicit integral form of the cocycle twist of \cite[Section 6]{BY}, and the analogue for $A_B(\zeta)$ of the decomposition of a localization into rank-one algebras obtained by Cooney, Ganev and Jordan \cite[Proposition 2.13, Theorem 2.14]{CGJ} for the quantized Weyl algebras considered there, over the complex numbers and for $\ell$ odd. Theorem \ref{YAM7Mpzm} allows an arbitrary base and arbitrary parameters in (1), (2), (3) and (5), and determines the generic Brauer class and its residues in every rank.

We now turn to the third question. The Brauer class is an invariant of $A$. Let $\cA$ be the algebra over $B[q^{\pm1}]$ defined by the same relations with $\zeta$ replaced by an indeterminate $q$. The deformation $\cA$ induces a Poisson bracket on $Z$ \cite{Hayashi,DCK}, for which $B$ is Poisson central. Put $\theta=\ell^2\zeta^{-1}$. When $B$ is a domain and the $h_i$ are nonzero, put $F=\Frac B$ and $M=\Frac Z$, let $D_i=V(H_i)$, and let $\kappa_i$ be the function field of $D_i$. For logarithmic symplectic structures and their residues we refer to \cite{Pym18}. A Brauer residue along $D_i$ is a class in $\kappa_i^\times/\kappa_i^{\times\ell}$, whereas the residue of a logarithmic form is a differential form on $D_i$.

\begin{introtheorem}[Brauer and logarithmic residues]\label{YAMMTxbz}
Assume that $B$ is a smooth integral $\kk$-algebra and that $h_1,\ldots,h_n$ are units of $B$.
\begin{enumerate}
\item The Poisson bivector is a nondegenerate logarithmic bivector along the relative simple normal crossing divisor $D=D_1\cup\cdots\cup D_n$, which is both the ramification divisor of $[A\otimes_ZM]$ and the complement of the Azumaya locus. We write $\omega$ for the relative logarithmic symplectic form inverse to it.
\item The residue of $\omega$ along $D_i$ is $-\theta^{-1}d\log r_i$, where $r_i$ is the restriction of $U_i\prod_{j\neq i}H_j^{-c_{ij}}$ to $D_i$, and the class of $r_i$ in $\kappa_i^\times/\kappa_i^{\times\ell}$ is the residue of $[A\otimes_ZM]$ along $D_i$.
\item If $\kk$ has characteristic zero, the residue of $\omega$ along $D_i$ determines $r_i$ up to a factor in $F^\times$, whereas the Brauer residue determines $d\log r_i$ only up to $\ell\,d\log\kappa_i^\times$.
\item Replacing $C$ by $C+\ell C'$, where $C'$ is an integral skew-symmetric matrix, leaves $A$ and its Brauer class unchanged, replaces $r_i$ by $r_i\prod_{j\neq i}H_j^{-\ell c'_{ij}}$, and changes the residue of $\omega$ along $D_i$ if and only if $c'_{ij}\neq0$ in $\kk$ for some $j\neq i$.
\end{enumerate}
\end{introtheorem}

The two invariants of Theorem \ref{YAMMTxbz} come from one element of Milnor $K$-theory. Put
\begin{align*}
\nu_C=\sum_i\{U_i,H_i\}+\sum_{i<j}c_{ij}\{H_i,H_j\}\in K_2^M(M).
\end{align*}
By bilinearity and antisymmetry of symbols, Theorem \ref{YAM7Mpzm}(4) says that $[A\otimes_ZM]$ is the image of $\nu_C$ under the Galois symbol $K_2^M(M)/\ell\to\Br(M)[\ell]$ defined by $\zeta$, and $\theta\omega$ is its image under $d\log\colon K_2^M(M)\to\Omega^2_{M/F}$. The tame symbol of $\nu_C$ along $D_i$ is $r_i$. Given this lift, parts (2) and (3) follow from the standard compatibility of tame symbols with logarithmic differentials. The deformation and the decomposition of Theorem \ref{YAM7Mpzm}(2) are what produce the lift $\nu_C$ itself. Part (4) shows that it depends on $C$ and not only on $A$: replacing $C$ by $C+\ell C'$ replaces $\cA$ by another deformation of the same algebra. In characteristic zero, the logarithmic residues determine $C$ in the fixed coordinates $U_i,V_i$, whereas the Brauer residues determine only its reduction modulo $\ell$.

The central fibers depend only on $A$, whereas the Poisson rank at a point depends on the deformation. A fixed fiber can therefore carry different Poisson ranks for different deformations. For a fixed deformation, two points of equal Poisson rank can also have non-isomorphic fibers, so that the rank does not determine the fiber. Both occur for $n=2$. Take $B=\kk$ algebraically closed of characteristic zero and $h_1=h_2=1$, and write $c=c_{12}$. The values $c=0$ and $c=\ell$ give the same algebra. The rank of the Poisson bracket and the simple modules of the fiber at a point of the center are as follows (Example \ref{YAM5YC9X}).
\begin{align*}
\begin{array}{ccccc}
c & \text{point of the center} & \text{Poisson rank} & \text{dimension of simple modules} & \text{number of simple modules}\\
\hline
0 & w_1^\ell=w_2^\ell=0 & 0 & 1 & \ell^2\\
\ell & w_1^\ell=w_2^\ell=0 & 2 & 1 & \ell^2\\
\ell & w_1^\ell=0,\ w_2^\ell\neq0 & 2 & \ell & \ell
\end{array}
\end{align*}
The first two rows illustrate the first statement, and the last two the second. The second is consistent with the theorem of Brown and Gordon, which concerns symplectic cores and not loci of equal rank. We now return to an arbitrary commutative $\kk$-algebra $B$ and arbitrary $h_1,\ldots,h_n\in B$. Let $\fp\in\Spec Z$ and let $\Omega$ be an algebraically closed field containing the residue field $\kappa(\fp)$. Let $J$ be the set of indices with $H_i\notin\fp$, and $I$ the set of indices with $H_i\in\fp$ for which $U_i$ or $V_i$ does not lie in $\fp$. We write $C_{II}$ for the submatrix of $C$ with rows and columns in $I$.

\begin{introtheorem}[Central fibers]\label{YAMSePzm}
\begin{enumerate}
\item The rank of the Poisson bracket at $\fp$ is $2|J|+\rk_{\kappa(\fp)}C_{II}$, where $C_{II}$ is reduced into $\kappa(\fp)$.
\item Let $d_1\mid\cdots\mid d_r$ be the positive integers such that $C_{II}$ is congruent over $\ZZ$ to $\bigoplus_k\begin{psmallmatrix}0&d_k\\-d_k&0\end{psmallmatrix}\oplus0$. Every simple module over $A\otimes_Z\Omega$ has dimension $\ell^{|J|}\prod_{k=1}^{r}\ell/\gcd(\ell,d_k)$, and there are $\ell^{|I|-2r}\prod_k\gcd(\ell,d_k)^2$ of them up to isomorphism.
\end{enumerate}
\end{introtheorem}

More precisely, the semisimple quotient of the geometric fiber $\bar A=A\otimes_Z\Omega$ is
\begin{align*}
\bar A/\operatorname{Jac}(\bar A)\cong M_{\ell^{|J|}}(\Omega)\otimes_\Omega\Omega^\alpha[(\ZZ/\ell)^I],
\end{align*}
where the commutator bicharacter of the cocycle $\alpha$ is given by $C_{II}$, up to signs. Thus $C_{II}$ contributes to the Poisson rank through its rank over the residue field, whereas the dimensions and the number of simple modules depend on its alternating elementary divisors modulo $\ell$. In positive characteristic the bivector can vanish at a point whose simple modules have dimension greater than one (Example \ref{YAMUJ6yU}). The proof factors out a nilpotent ideal generated by normal elements, such as the $w_i$ for $i\in I$, and identifies the quotient with a matrix algebra tensored with a twisted group algebra. In higher rank, Bera and Mukherjee classified the simple modules of maximal dimension \cite{BM}, which by Theorem \ref{YAMSePzm} are those over the Azumaya locus, and Mukherjee and Bera classified all simple modules in rank two, allowing parameters of different orders \cite{MBrank2}. Theorem \ref{YAMSePzm} assumes a common root of unity, but it holds in every rank, over every base, and at every geometric point of the center, including the points where several divisors $V(H_i)$ meet.

Finally, we turn to the fourth question. When $\sigma=\id$ there is no section ideal, since a nonzero derivation of a commutative ring is not inner, even after localization at regular elements. For graded simplicity its role is played by the homogeneous $\delta$-stable ideals \cite{AMdiff}, as in the ungraded criterion of \cite[Proposition 4.22]{ORS}. In positive characteristic, $R[t;\delta]$ is finite over its center when $R$ is a finitely generated commutative algebra over a field and $\delta$ is linear, and in the restricted case the zeros of the derivation take the place of the divisors $V(H_i)$.

\begin{introtheorem}[Differential polynomial rings]\label{YAMWAPaF}
Let $R$ be a domain which is finitely generated over a field $\kk$ of characteristic $p>0$, and let $\delta$ be a nonzero $\kk$-linear derivation of $R$ with $\delta^p=c\delta$ for some $c\in R$. Then the center of $R[t;\delta]$ is the polynomial ring $R^\delta[t^p-ct]$ over $R^\delta=\ker\delta$. Moreover, $R[t;\delta]$ is Azumaya of rank $p^2$ at a prime $P$ of its center if and only if $\delta(a)^p\notin P$ for some $a\in R$.
\end{introtheorem}

The description of the center is the commutative form of Jacobson's theorem on $p$-polynomials \cite{Jacobson}, and for the Weyl algebra the Azumaya property is due to Revoy \cite{Revoy}. For $R=\kk[y]$, the Azumaya property after inverting $\delta(y)^p$ is due to Irving \cite[Theorem 5.4]{Irving79}. Theorem \ref{YAMWAPaF} gives the Azumaya locus exactly for every finitely generated domain and every restricted derivation. The criterion itself holds over $R^\delta[t^p-ct]$ for any commutative ring of characteristic $p$ with $c\in R^\delta$, and the hypotheses serve to identify this subring with the center. Since $\Spec R\to\Spec R^\delta$ is a homeomorphism, the non-Azumaya locus is the inverse image of the zero set of $\delta$ in $\Spec R$, and in contrast with Theorem \ref{YAM7Mpzm} it need not be a divisor (Example \ref{YAM6Qp59}).

These results bring us back to the normal element $w=1+xt$. Its central power cuts out the non-Azumaya locus, and for the family $A_B(\zeta)$ the hypersurfaces $w_i^\ell=0$ carry, under the hypotheses of Theorem \ref{YAMMTxbz}, both the ramification of the generic Brauer class and the poles of the logarithmic symplectic form. The residues of these two invariants are compared through a common element of Milnor $K$-theory, which depends on the deformation. The Poisson rank and the simple modules of the central fibers read the same matrix $C_{II}$ in two different ways, and neither determines the other. When $\sigma=\id$, the obstruction to the Azumaya property comes from the coefficient ring rather than from central powers of normal elements, and we do not treat the two cases in a common framework.

\subsection*{Organization of the paper}
In Section \ref{YAMJMBna}, we study section ideals and prove Theorem \ref{YAMp3mgK}. In Section \ref{YAMp7eC6}, we study the quantized Weyl algebras $A_B(\zeta)$ and prove Theorems \ref{YAM7Mpzm}, \ref{YAMMTxbz} and \ref{YAMSePzm}. In Section \ref{YAMc39we}, we treat differential polynomial rings and prove Theorem \ref{YAMWAPaF}.

\section{Section ideals}\label{YAMJMBna}

In this section, we describe the twisted derivations of a commutative ring through the fixed divisor of the automorphism, introduce the section ideal, and prove Theorem \ref{YAMp3mgK}.

Rings are associative and unital, and ring homomorphisms preserve units. Ideals are two-sided unless stated otherwise. For a ring $A$ we write $Z(A)$ for its center and $[a,b]=ab-ba$. The \emph{commutator ideal} $\cC(A)$ is the ideal generated by all commutators $[a,b]$. It is the smallest ideal with commutative quotient.

Let $R$ be a commutative ring. An element of $R$ is \emph{regular} if it is not a zero-divisor. We write $S_R$ for the multiplicative set of regular elements and $Q(R)=S_R^{-1}R$ for the total ring of fractions, so that $R\subseteq Q(R)$. If $R$ is a domain, $Q(R)=\Frac R$ is usually denoted $K$. For $R$-submodules $M,N$ of $Q(R)$ we write
\begin{align*}
(N:_RM)=\{a\in R:aM\subseteq N\},\qquad (N:_{Q}M)=\{f\in Q(R):fM\subseteq N\}.
\end{align*}
Every automorphism $\sigma$ of $R$ maps $S_R$ onto itself and therefore extends uniquely to an automorphism of $Q(R)$, still denoted $\sigma$. We put
\begin{align*}
I_\sigma=\bigl(r-\sigma(r):r\in R\bigr)\subseteq R,\qquad R^\sigma=\{r\in R:\sigma(r)=r\}.
\end{align*}
Since $\sigma(r)-\sigma^2(r)=s-\sigma(s)$ with $s=\sigma(r)$, we have $\sigma(I_\sigma)=I_\sigma$.

Let $R$ be a ring and $\sigma$ an automorphism of $R$. A \emph{$\sigma$-derivation} is an additive map $\delta\colon R\to R$ with
\begin{align}\label{YAMNut4k}
\delta(ab)=\sigma(a)\delta(b)+\delta(a)b\qquad(a,b\in R).
\end{align}
For $c\in R$, the map $\delta_c(r)=cr-\sigma(r)c$ is a $\sigma$-derivation. Such derivations are called \emph{inner}. We write $\Der_\sigma(R)$ for the set of $\sigma$-derivations, $\Inn_\sigma(R)$ for the inner ones, and, when $R$ is commutative, $\Out_\sigma(R)=\Der_\sigma(R)/\Inn_\sigma(R)$. These are $Z(R)$-modules.

The Ore extension $A=R[t;\sigma,\delta]$ is the ring containing $R$ as a subring, free as a left $R$-module on $1,t,t^2,\dots$, with
\begin{align}\label{YAMHcNXn}
tr=\sigma(r)t+\delta(r)\qquad(r\in R).
\end{align}
Since $\sigma$ is bijective, $A$ is also free as a right $R$-module on the powers of $t$. Every $f\in A$ can be written uniquely as $f=\sum_{i=0}^na_it^i$. If $a_n\neq0$ we put $\deg f=n$ and call $\lc(f)=a_n$ the \emph{leading coefficient}. The filtration $F_nA=\bigoplus_{i\leq n}Rt^i$ is multiplicative, and $\gr A\cong R[\tau;\sigma]$, the skew polynomial ring with $\tau r=\sigma(r)\tau$. For a left ideal $J$ and $n\geq0$ we write
\begin{align*}
\lc_n(J)=\{\lc(f):f\in J,\ \deg f=n\}\cup\{0\}.
\end{align*}
If $J$ is a left ideal, each $\lc_n(J)$ is a left ideal of $R$. If moreover $Jt\subseteq J$, then $\lc_n(J)\subseteq\lc_{n+1}(J)$.

If $R$ is a domain, then $\lc(fg)=\lc(f)\sigma^{\deg f}(\lc(g))$, so $\deg(fg)=\deg f+\deg g$ and $A$ is a domain. A change of variable $t'=t-v$, $v\in R$, gives $A=R[t';\sigma,\delta']$ with $\delta'(r)=\delta(r)-vr+\sigma(r)v$, that is, $\delta'=\delta-\delta_v$.

We shall use the universal property of $A$ in the following form \cite[Chapter 2]{GW}: if $\phi\colon R\to E$ is a ring homomorphism and $e\in E$ satisfies $e\phi(r)=\phi(\sigma(r))e+\phi(\delta(r))$ for all $r\in R$, then $\phi$ extends uniquely to a ring homomorphism $A\to E$ with $t\mapsto e$.

Let $\Gamma$ be an abelian group, written additively, and let $R=\bigoplus_{g\in\Gamma}R_g$ be a $\Gamma$-graded ring. If $\sigma(R_g)=R_g$ for all $g$ and $\delta$ is homogeneous of degree $\gamma$, that is $\delta(R_g)\subseteq R_{g+\gamma}$, then
\begin{align}\label{YAMfb8sN}
A_g=\bigoplus_{i\geq0}R_{g-i\gamma}t^i
\end{align}
defines a $\Gamma$-grading of $A$ with $R$ graded and $\deg t=\gamma$, since \eqref{YAMHcNXn} is homogeneous. For nonabelian groups the twisted compatibility conditions of \cite{AMore} are needed. We only consider abelian gradings. A graded ring is \emph{graded simple} if its only homogeneous ideals are $0$ and the whole ring. An ideal $I$ of $R$ is \emph{$\delta$-stable} if $\delta(I)\subseteq I$.

If $S$ is a multiplicative set of homogeneous regular elements of a commutative graded ring $R$, the localization $S^{-1}R$ is graded, with $\deg(r/s)=\deg r-\deg s$ for homogeneous $r$, and $R\subseteq S^{-1}R$ is a graded subring: an element of $R$ lies in $(S^{-1}R)_g$ only if it lies in $R_g$.

We also need some standard facts on Krull domains \cite[Chapter 1]{Fossum}. Let $R$ be a Krull domain with field of fractions $K$, and let $X^1(R)$ be its set of height-one primes. We write $v_\fp$ for the normalized valuation of $R_\fp$, and for a nonzero ideal $I$ of $R$ we put $v_\fp(I)=\min\{v_\fp(a):0\neq a\in I\}$. A \emph{divisor} is a finite formal sum $D=\sum_\fp n_\fp[\fp]$ with $n_\fp\in\ZZ$. It is effective if all $n_\fp\geq0$. We put
\begin{align*}
R(D)=\{f\in K^\times: v_\fp(f)+n_\fp\geq0\text{ for all }\fp\in X^1(R)\}\cup\{0\},
\end{align*}
a divisorial fractional ideal. It is principal if and only if $D$ is the divisor $\operatorname{div}(f)=\sum_\fp v_\fp(f)[\fp]$ of some $f\in K^\times$, that is, if and only if the class of $D$ in the divisor class group $\Cl(R)$ vanishes \cite[Sections 3--6]{Fossum}. The \emph{polar divisor} of $f\in K^\times$ is $P(f)=\sum_\fp\max(0,-v_\fp(f))[\fp]$, and $P(0)=0$.

\begin{lemma}\label{YAMPnAnQ}
Let $R$ be a Krull domain and $I$ a nonzero ideal. Then $D_I=\sum_\fp v_\fp(I)[\fp]$ is a well-defined effective divisor and $(R:_KI)=R(D_I)$. Moreover $(R:_KI)=R$ if and only if $I$ is contained in no height-one prime.
\end{lemma}

\begin{proof}
If $0\neq a\in I$, then $v_\fp(I)\leq v_\fp(a)$, and the latter vanishes for all but finitely many $\fp$. Hence $D_I$ is a divisor. For $f\in K$ we have $fI\subseteq R$ if and only if $v_\fp(fa)\geq0$ for all $a\in I$ and all $\fp$, because $R=\bigcap_\fp R_\fp$. This holds if and only if $v_\fp(f)+v_\fp(I)\geq0$ for all $\fp$, since the minimum defining $v_\fp(I)$ is attained. This proves $(R:_KI)=R(D_I)$. If $I\not\subseteq\fp$ for all $\fp\in X^1(R)$, then $D_I=0$ and $R(0)=R$. Conversely, if $I\subseteq\fp$ for some height-one prime $\fp$, then $v_\fp(I)\geq1$. By the approximation theorem for Krull domains \cite[Chapter VII, Section 1, Number 5]{BourbakiAC} there is $f\in K$ with $v_\fp(f)=-1$ and $v_\fq(f)\geq0$ for $\fq\neq\fp$, so that $f\in R(D_I)\setminus R$.
\end{proof}

The $\sigma$-derivations of a commutative ring $R$ are controlled by $I_\sigma$. Indeed, expanding $\delta(ab)=\delta(ba)$ with \eqref{YAMNut4k} gives, for every $\delta\in\Der_\sigma(R)$ and all $a,b\in R$,
\begin{align}\label{YAML3qia}
\delta(a)\bigl(b-\sigma(b)\bigr)=\delta(b)\bigl(a-\sigma(a)\bigr).
\end{align}

\begin{proposition}\label{YAMW3edE}
Suppose that $I_\sigma$ contains a regular element. Then every $\delta\in\Der_\sigma(R)$ is of the form $\delta=u(\id-\sigma)$ for a unique $u=u_\delta\in Q(R)$. The map $\delta\mapsto u_\delta$ is an isomorphism of $R$-modules
\begin{align*}
\Der_\sigma(R)\xrightarrow{\ \sim\ }(R:_QI_\sigma)=\{u\in Q(R):uI_\sigma\subseteq R\},
\end{align*}
which maps $\Inn_\sigma(R)$ onto $R$. Consequently $\Out_\sigma(R)\cong(R:_QI_\sigma)/R$. Explicitly, if $c=\sum_kr_k(b_k-\sigma(b_k))$ is regular, then
\begin{align}\label{YAMrqGTt}
u_\delta=c^{-1}e,\qquad e=\sum_kr_k\,\delta(b_k)\in R.
\end{align}
\end{proposition}

\begin{proof}
Let $c$ and $e$ be as in \eqref{YAMrqGTt}. By \eqref{YAML3qia}, for every $a\in R$,
\begin{align*}
\delta(a)c=\sum_kr_k\,\delta(a)(b_k-\sigma(b_k))=\sum_kr_k\,\delta(b_k)(a-\sigma(a))=e\,(a-\sigma(a)).
\end{align*}
Since $c$ is invertible in $Q(R)$, $\delta(a)=u(a-\sigma(a))$ with $u=c^{-1}e$. If also $\delta=u'(\id-\sigma)$, then $(u-u')(a-\sigma(a))=0$ for all $a$, hence $(u-u')c=0$ and $u=u'$. The element $u_\delta$ satisfies $u_\delta(a-\sigma(a))=\delta(a)\in R$, so $u_\delta I_\sigma\subseteq R$. Conversely, if $uI_\sigma\subseteq R$, then $u(\id-\sigma)$ maps $R$ to $R$, and it is a $\sigma$-derivation because
\begin{align*}
u\bigl(ab-\sigma(a)\sigma(b)\bigr)=\sigma(a)\,u\bigl(b-\sigma(b)\bigr)+u\bigl(a-\sigma(a)\bigr)b.
\end{align*}
The two constructions are mutually inverse and $R$-linear. For $c\in R$ the inner derivation is $\delta_c=c(\id-\sigma)$, so $\Inn_\sigma(R)$ corresponds to $R\subseteq(R:_QI_\sigma)$. Conversely, if $u_\delta\in R$, then $\delta=\delta_{u_\delta}$.
\end{proof}

We call $u_\delta$ the \emph{representative} of $\delta$. Over a domain the hypothesis of Proposition \ref{YAMW3edE} just says $\sigma\neq\id$. For factorial $\mathbb C$-algebras the module $\Der_\sigma(R)$ was described by Hartwig, Larsson and Silvestrov \cite[Theorem 2]{HLS}, and their argument applies to any factorial domain: it is free of rank one, generated by $(\id-\sigma)/g$, where $g$ is a greatest common divisor of $(\id-\sigma)(R)$. Over a Krull domain, which need not be factorial, the module is reflexive of rank one and is described by a divisor.

\begin{proposition}
Let $R$ be a Krull domain with field of fractions $K$, and let $\sigma\neq\id$. Put $D_\sigma=\sum_{\fp\in X^1(R)}v_\fp(I_\sigma)[\fp]$, the \emph{fixed divisor} of $\sigma$. Then:
\begin{enumerate}
\item $\Der_\sigma(R)\cong R(D_\sigma)$ and $\Out_\sigma(R)\cong R(D_\sigma)/R$.
\item every $\sigma$-derivation is inner if and only if $I_\sigma$ is contained in no height-one prime.
\item for every $\delta$, the polar divisor satisfies $P(u_\delta)\leq D_\sigma$.
\item every prime in the support of $D_\sigma$ is $\sigma$-stable, and $\sigma$ preserves $v_\fp$ for such $\fp$.
\end{enumerate}
\end{proposition}

\begin{proof}
Parts (1) and (2) follow from Proposition \ref{YAMW3edE} and Lemma \ref{YAMPnAnQ}. For (3), $u_\delta\in R(D_\sigma)$ means $v_\fp(u_\delta)\geq-v_\fp(I_\sigma)$, so $\max(0,-v_\fp(u_\delta))\leq v_\fp(I_\sigma)$. For (4), if $v_\fp(I_\sigma)>0$, then $I_\sigma\subseteq\fp$, so $\sigma(r)\equiv r\pmod\fp$ for all $r$ and hence $\sigma(\fp)\subseteq\fp$. Applying this to $\sigma^{-1}$, which satisfies $I_{\sigma^{-1}}=\sigma^{-1}(I_\sigma)=I_\sigma$, gives $\sigma(\fp)=\fp$. Then $\sigma(R_\fp)=R_\fp$, so $v_\fp\circ\sigma$ is a normalized discrete valuation with the same valuation ring, that is, $v_\fp\circ\sigma=v_\fp$.
\end{proof}

\begin{proposition}\label{YAMZq6ym}
Let $R$ be graded by an abelian group $\Gamma$, let $\sigma$ preserve degrees, and let $\delta$ be homogeneous of degree $\gamma$. Suppose that $I_\sigma$ contains a homogeneous regular element $c$. Then $c$ can be written as $\sum_kr_k(b_k-\sigma(b_k))$ with $r_k,b_k$ homogeneous and $\deg r_k+\deg b_k=\deg c$, and the representative $u_\delta=c^{-1}e$ is homogeneous of degree $\gamma$ in the graded ring $S_h^{-1}R$, where $S_h$ is the set of homogeneous regular elements.
\end{proposition}

\begin{proof}
For $r=\sum_gr_g$ we have $r-\sigma(r)=\sum_g(r_g-\sigma(r_g))$ with $r_g-\sigma(r_g)\in R_g$. Hence $I_\sigma$ is generated by the homogeneous elements $b-\sigma(b)$ with $b$ homogeneous, and it is a homogeneous ideal. Write $c=\sum_k\rho_k(b_k-\sigma(b_k))$ with $b_k$ homogeneous and $\rho_k\in R$, and replace each $\rho_k$ by its component of degree $\deg c-\deg b_k$. The equality persists because both sides are homogeneous of degree $\deg c$. Then $e=\sum_kr_k\delta(b_k)$ is homogeneous of degree $\deg c+\gamma$, and $u_\delta=e/c$ has degree $\gamma$.
\end{proof}

\begin{example}\label{YAMJx7mr}
Assume $\operatorname{char}\kk\neq2$, and let $R=\kk[a,b,c]/(ac-b^2)$, with $\sigma(a)=q^2a$, $\sigma(b)=qb$, $\sigma(c)=c$ for some $q\in\kk^\times$ with $q^2\neq1$. This is a normal domain, the ring of invariants of $\kk[y_1,y_2]$ under $y\mapsto-y$, with $a=y_1^2$, $b=y_1y_2$, $c=y_2^2$. Grade $R$ by the weight $\omega(a)=2$, $\omega(b)=1$, $\omega(c)=0$. Then $\sigma$ multiplies elements of weight $k$ by $q^k$, so every $r-\sigma(r)$ has no component of weight zero and lies in $(a,b)$. Since $a=(1-q^2)^{-1}(a-\sigma(a))$ and $b=(1-q)^{-1}(b-\sigma(b))$ lie in $I_\sigma$, we get $I_\sigma=(a,b)=:\fp_1$. This is a height-one prime, with $R/\fp_1\cong\kk[c]$. Put $\fp_2=(b,c)$. In $R_{\fp_1}$ the element $c$ is a unit, $b$ is a uniformizer and $a=b^2c^{-1}$, so $v_{\fp_1}(a)=2$ and $v_{\fp_1}(b)=1$. Hence $D_\sigma=[\fp_1]$. Since $\operatorname{div}(a)=2[\fp_1]$, $\operatorname{div}(b)=[\fp_1]+[\fp_2]$ and $\operatorname{div}(c)=2[\fp_2]$, the element $u=b/a=c/b$ has $\operatorname{div}(u)=[\fp_2]-[\fp_1]$ and $P(u)=[\fp_1]$. It represents the $\sigma$-derivation
\begin{align*}
\delta(a)=(1-q^2)b,\qquad\delta(b)=(1-q)c,\qquad\delta(c)=0,
\end{align*}
which is not inner, and $\Out_\sigma(R)\cong R([\fp_1])/R$. The class of $[\fp_1]$ generates $\Cl(R)\cong\ZZ/2$.
\end{example}

\begin{example}\label{YAMV7hcV}
Let $\operatorname{char}\kk\neq2$, $R=\kk[x^2,x^3]\subseteq\kk[x]$, and $\sigma(x)=-x$, which restricts to an automorphism of $R$. For $r\in R$, $r-\sigma(r)$ is twice the odd part of $r$, so $I_\sigma=x^3R$, the span of the monomials $x^n$ with $n=3$ or $n\geq5$. The element $u=x\in K$ satisfies $uI_\sigma=x^4R\subseteq R$. Hence $\delta=x(\id-\sigma)$ is a $\sigma$-derivation of $R$, with $\delta(x^2)=0$ and $\delta(x^3)=2x^4$. It is not inner, because $x\notin R$. We return to this example in Example \ref{YAMReVSg}.
\end{example}

From now on, unless stated otherwise, $R$ is a commutative ring, $\sigma$ an automorphism of $R$ and $\delta\in\Der_\sigma(R)$, and $I_\sigma$ contains a regular element $c$. We write $Q=Q(R)$, $u=u_\delta\in Q$ for the representative of Proposition \ref{YAMW3edE}, $e=cu\in R$, and $A=R[t;\sigma,\delta]$.

\begin{lemma}\label{YAMPgyUS}
\begin{enumerate}
\item The map $\delta_Q=u(\id-\sigma)$ is a $\sigma$-derivation of $Q$ extending $\delta$. The inclusion $R\subseteq Q$ extends to an injective ring homomorphism $A\to Q[t;\sigma,\delta_Q]$, and in the latter ring $(t-u)f=\sigma(f)(t-u)$ for all $f\in Q$. In particular $Q[t;\sigma,\delta_Q]=Q[s;\sigma]$ with $s=t-u$.
\item There is a unique ring homomorphism $\varepsilon_\delta\colon A\to Q$ which is the inclusion on $R$ and sends $t$ to $u$. Its image is $R[u]$, and $\varepsilon_\delta\bigl(\sum_ia_it^i\bigr)=\sum_ia_iu^i$.
\item The kernel $J_\delta=\ker\varepsilon_\delta$ is a proper ideal of $A$, $J_\delta\cap R=0$, and $ct-e$ is a nonzero element of $J_\delta$. If $R$ is a domain, $J_\delta$ is completely prime.
\end{enumerate}
\end{lemma}

\begin{proof}
(1) The first assertion is the computation in the proof of Proposition \ref{YAMW3edE}, carried out in $Q$. The universal property gives a homomorphism $A\to Q[t;\sigma,\delta_Q]$ with $t\mapsto t$. It is injective because it maps the left $R$-basis $\{t^i\}$ to the left $Q$-basis $\{t^i\}$ and $R\subseteq Q$. For $f\in Q$, $(t-u)f=\sigma(f)t+u(f-\sigma(f))-uf=\sigma(f)(t-u)$.
(2) In the commutative ring $Q$ we have $u\,r=\sigma(r)u+u(r-\sigma(r))=\sigma(r)u+\delta(r)$, so the universal property applies.
(3) Since $\varepsilon_\delta(1)=1$, $J_\delta$ is proper, and $\varepsilon_\delta$ is injective on $R$. The element $ct-e$ has leading coefficient $c\neq0$ and $\varepsilon_\delta(ct-e)=cu-e=0$. If $R$ is a domain, $Q$ is a field, so $A/J_\delta\cong R[u]$ is a domain.
\end{proof}

\begin{definition}
The ideal $J_\delta=\ker\varepsilon_\delta$ is the \emph{section ideal} of $A$.
\end{definition}

Thus $A/J_\delta\cong R[u]$, the coordinate ring of the closure of the graph of $u$. The ideal $J_\delta$ depends only on the ring extension $R\subseteq A$.

\begin{proposition}\label{YAMRViSd}
Let $\cC=\cC(A)$ be the commutator ideal of $A$.
\begin{enumerate}
\item For every $f\in A$ of degree at most $n$, $c^nf\equiv\rho\pmod{\cC}$ for an element $\rho\in R$ with $\rho=c^n\varepsilon_\delta(f)$ in $Q$.
\item $J_\delta=\{f\in A:sf\in\cC\text{ for some regular }s\in R\}=\{f\in A:c^nf\in\cC\text{ for some }n\geq0\}$.
\item Let $P$ be an ideal of $A$ such that $A/P$ is commutative, $P\cap R=0$, and every regular element of $R$ is a non-zero-divisor on $A/P$. Then $P=J_\delta$. Conversely, $J_\delta$ has these three properties.
\item If $R$ is a domain, $J_\delta$ is the unique completely prime ideal $P$ of $A$ with $P\cap R=0$ and $A/P$ commutative.
\end{enumerate}
\end{proposition}

\begin{proof}
(1) For $b\in R$, $[t,b]=(\sigma(b)-b)t+\delta(b)\in\cC$, so $(b-\sigma(b))t\equiv\delta(b)$ modulo $\cC$. Writing $c=\sum_kr_k(b_k-\sigma(b_k))$ as in \eqref{YAMrqGTt}, we get $ct\equiv\sum_kr_k\delta(b_k)=e$ modulo $\cC$. Since $A/\cC$ is commutative, for $f=\sum_{i\leq n}a_it^i$,
\begin{align*}
c^nf\equiv\sum_{i\leq n}a_ic^{n-i}(ct)^i\equiv\sum_{i\leq n}a_ic^{n-i}e^i=:\rho\pmod\cC,
\end{align*}
and in $Q$ we have $\rho=\sum_ia_ic^{n-i}(cu)^i=c^n\varepsilon_\delta(f)$.

(2) Since $A/J_\delta\cong R[u]$ is commutative, $\cC\subseteq J_\delta$. If $sf\in\cC$ with $s$ regular, then $s\varepsilon_\delta(f)=0$ in $Q$, where $s$ is a unit, so $f\in J_\delta$. Conversely, if $f\in J_\delta$ has degree at most $n$, then the element $\rho$ of (1) equals $c^n\varepsilon_\delta(f)=0$, so $c^nf\in\cC$.

(3) Let $P$ be as in the statement. Then $\cC\subseteq P$. If $f\in J_\delta$, then $c^nf\in\cC\subseteq P$ by (2), and $f\in P$ because $c$ is a non-zero-divisor on $A/P$. If $f\in P$, the element $\rho\in R$ of (1) lies in $P+\cC=P$, hence $\rho\in P\cap R=0$, and $c^n\varepsilon_\delta(f)=\rho=0$ in $Q$ gives $f\in J_\delta$. The converse follows from Lemma \ref{YAMPgyUS}: $A/J_\delta\cong R[u]\subseteq Q$, and regular elements of $R$ are units of $Q$.

(4) If $R$ is a domain and $P$ is completely prime with $P\cap R=0$, then $A/P$ is a domain containing $R$, so nonzero elements of $R$ are non-zero-divisors on $A/P$, and (3) applies. By Lemma \ref{YAMPgyUS}(3), $J_\delta$ is completely prime.
\end{proof}

\begin{corollary}\label{YAMGv8Z7}
\begin{enumerate}
\item Let $\alpha\in R^\times$ and $\beta\in R$, and put $t'=\alpha t+\beta$. Then $A=R[t';\sigma,\delta']$ with $\delta'=\alpha\delta+\beta(\id-\sigma)$, $u_{\delta'}=\alpha u+\beta$, and $J_{\delta'}=J_\delta$.
\item $J_\delta/\cC(A)$ is the $S_R$-torsion submodule of the commutative ring $A/\cC(A)$. In particular $J_\delta=\cC(A)$ if and only if $A/\cC(A)$ is $S_R$-torsion-free.
\end{enumerate}
\end{corollary}

\begin{proof}
(1) For $r\in R$,
\begin{align*}
t'r=\alpha(\sigma(r)t+\delta(r))+\beta r=\sigma(r)t'+\alpha\delta(r)+\beta(r-\sigma(r)),
\end{align*}
which gives $\delta'$ and its representative. The equality $J_{\delta'}=J_\delta$ follows from Proposition \ref{YAMRViSd}(3), which characterizes both ideals in terms of $R\subseteq A$ alone. Part (2) is a restatement of Proposition \ref{YAMRViSd}(2).
\end{proof}

\begin{example}
If $\delta=0$, then $u=0$ and $J_\delta=tA$. The commutator ideal is generated by the elements $[t,b]=(\sigma(b)-b)t$, so $\cC(A)=I_\sigma tA$. For $R=\kk[x]$ and $\sigma(x)=qx$ with $q\neq1$ this gives $\cC(A)=xtA\subsetneq tA=J_\delta$. The element $t$ is $x$-torsion modulo $\cC(A)$.
\end{example}

We next describe the generators of the section ideal.
For $n\geq0$ let $R[u]_{\leq n}=R+Ru+\dots+Ru^{n}\subseteq Q$, and for $n\geq1$ put
\begin{align*}
\Lambda_n(u)=(R[u]_{\leq n-1}:_Ru^n)=\{a\in R:au^n\in R[u]_{\leq n-1}\},\qquad L_u=\Lambda_1(u).
\end{align*}
Thus $L_u=(R:_Ru)$, which we call the \emph{denominator ideal} of $u$. It contains $c$, since $cu=e\in R$.

\begin{lemma}\label{YAMrbt6q}
Let $\Phi\colon A\to R[T]$ be the isomorphism of left $R$-modules with $\Phi(\sum a_it^i)=\sum a_iT^i$, and let $\mathrm{ev}_u\colon R[T]\to Q$ be the evaluation $T\mapsto u$. Then $\mathrm{ev}_u\circ\Phi=\varepsilon_\delta$. Consequently $\Phi(J_\delta)=\ker(\mathrm{ev}_u)$, and $\Phi$ preserves degrees and leading coefficients.
\end{lemma}

\begin{proof}
Both maps send $\sum_ia_it^i$ to $\sum_ia_iu^i$, by Lemma \ref{YAMPgyUS}(2).
\end{proof}

Thus, as a filtered left $R$-module, the section ideal is the ideal of relations of $u$ over $R$. What depends on $\sigma$ is the multiplicative structure: $J_\delta$ is a two-sided ideal of a noncommutative ring.

\begin{proposition}\label{YAMpCtMN}
\begin{enumerate}
\item For $n\geq1$, $\lc_n(J_\delta)=\Lambda_n(u)$, and $\Lambda_1(u)\subseteq\Lambda_2(u)\subseteq\cdots$. Hence $\gr J_\delta=\bigoplus_{n\geq1}\Lambda_n(u)\tau^n$ inside $\gr A=R[\tau;\sigma]$.
\item $J_\delta\cap F_1A=\{a(t-u):a\in L_u\}$, where $a(t-u)=at-au\in A$.
\item Let $J^{(1)}=(J_\delta\cap F_1A)A$ be the right ideal generated by the elements of degree one. Then
\begin{align*}
J^{(1)}=\bigoplus_{n\geq0}L_u(t-u)t^n
\end{align*}
as left $R$-modules, and $\lc_n(J^{(1)})=L_u$ for all $n\geq1$.
\end{enumerate}
\end{proposition}

\begin{proof}
(1) An element $f=\sum_{i\leq n}a_it^i$ with $a_n\neq0$ lies in $J_\delta$ if and only if $a_nu^n=-\sum_{i<n}a_iu^i$. This shows $a_n\in\Lambda_n(u)$. Conversely, every $a\in\Lambda_n(u)$ is the leading coefficient of such an $f$, or is zero. If $au^n\in R[u]_{\leq n-1}$, then $au^{n+1}\in R[u]_{\leq n-1}u\subseteq R[u]_{\leq n}$, which gives the chain. The statement about $\gr J_\delta$ is a reformulation.

(2) An element $at+b$ lies in $J_\delta$ if and only if $au+b=0$, that is, $b=-au\in R$.

(3) Compute in $Q[t;\sigma,\delta_Q]$, using Lemma \ref{YAMPgyUS}(1). For $a\in L_u$ and $h=\sum_jh_jt^j\in A$,
\begin{align*}
a(t-u)h=\sum_ja\,(t-u)h_jt^j=\sum_ja\sigma(h_j)(t-u)t^j,
\end{align*}
and $a\sigma(h_j)\in L_u$ because $L_u$ is an ideal of $R$. Hence $J^{(1)}\subseteq\sum_{n}L_u(t-u)t^n$. The reverse inclusion is clear, since $a(t-u)t^n\in J^{(1)}$. A nonzero element of $L_u(t-u)t^n$ has degree $n+1$ and leading coefficient in $L_u$. Hence the sum is direct, and an element $\sum_na_n(t-u)t^n$ with $a_N\neq0$ for the largest index $N$ has degree $N+1$ and leading coefficient $a_N$.
\end{proof}

\begin{definition}
An element $u\in Q$ is \emph{anti-integral} over $R$ if $\ker(\mathrm{ev}_u\colon R[T]\to Q)=L_u(T-u)R[T]$, the ideal generated by the linear polynomials $aT-au$ with $a\in L_u$.
\end{definition}

For a domain $R$ and $u\in K$, this is the case $d=1$ of the anti-integrality of degree $d$ of Oda, Sato and Yoshida \cite[Definition 1.5]{OSY93}, where the denominator ideal $I_{[u]}$ is $L_u$. For noetherian domains it agrees with the notion of \cite{OY88}, defined by $R[u]\cap R[u^{-1}]=R$ \cite[Remark 1.6]{OSY93}.

\begin{proposition}\label{YAM5mdCh}
The following conditions are equivalent:
\begin{enumerate}
\item $J_\delta=J^{(1)}$, that is, $J_\delta$ is generated as a right ideal by its elements of degree one.
\item $J_\delta=\bigoplus_{n\geq0}L_u(t-u)t^n$.
\item $\Lambda_n(u)=L_u$ for every $n\geq1$.
\item $u$ is anti-integral over $R$.
\end{enumerate}
When they hold, $J_\delta$ is also the two-sided ideal generated by the elements $a(t-u)$, $a\in L_u$, and $\gr J_\delta=\bigoplus_{n\geq1}L_u\tau^n$.
\end{proposition}

\begin{proof}
(1)$\Leftrightarrow$(2) by Proposition \ref{YAMpCtMN}(3). (1)$\Rightarrow$(3): compare leading coefficients using Proposition \ref{YAMpCtMN}(1),(3). (3)$\Rightarrow$(2): let $f\in J_\delta$ be of degree $n\geq1$. Its leading coefficient $a$ lies in $\Lambda_n(u)=L_u$, so $f-a(t-u)t^{n-1}\in J_\delta$ has degree less than $n$. Since $J_\delta\cap R=0$, induction on $n$ gives $f\in\sum_nL_u(t-u)t^n$. (2)$\Leftrightarrow$(4): by Lemma \ref{YAMrbt6q}, $\Phi$ maps $J_\delta$ onto $\ker(\mathrm{ev}_u)$ and maps $L_u(t-u)t^n$ onto $L_u(T-u)T^n$. Moreover $\bigoplus_nL_u(T-u)T^n=L_u(T-u)R[T]$. The last assertions follow from (2) and Proposition \ref{YAMpCtMN}.
\end{proof}

The equivalence of (3) and (4) in Proposition \ref{YAM5mdCh} is a statement about $\ker(\mathrm{ev}_u)$ alone, and holds for every element of $Q(R)$.

\begin{lemma}\label{YAMJAxvu}
Let $R$ be a commutative ring and $u\in Q(R)$. For $n\geq1$, the leading coefficients of the elements of $\ker(\mathrm{ev}_u)\subseteq R[T]$ of degree $n$, together with $0$, form the ideal $\Lambda_n(u)$. Moreover $u$ is anti-integral over $R$ if and only if $\Lambda_n(u)=L_u$ for all $n\geq1$.
\end{lemma}

\begin{proof}
A polynomial $\sum_{i\leq n}a_iT^i$ with $a_n\neq0$ lies in $\ker(\mathrm{ev}_u)$ if and only if $a_nu^n=-\sum_{i<n}a_iu^i$, which gives the first assertion. Since $R[T]$ is commutative, $L_u(T-u)R[T]=\bigoplus_{m\geq0}L_u(T-u)T^m$, and a nonzero element of this sum has its leading coefficient in $L_u$. Hence anti-integrality implies $\Lambda_n(u)=L_u$. Conversely, suppose that $\Lambda_n(u)=L_u$ for all $n$, and let $f\in\ker(\mathrm{ev}_u)$ have degree $n\geq1$ and leading coefficient $a$. Then $a\in L_u$, and $f-a(T-u)T^{n-1}\in\ker(\mathrm{ev}_u)$ has smaller degree. Since $\ker(\mathrm{ev}_u)\cap R=0$, induction on $n$ gives $f\in L_u(T-u)R[T]$.
\end{proof}

Anti-integrality of all elements of $K$ characterizes integrally closed domains. For noetherian Krull domains, the implication from normality to anti-integrality follows from \cite[Theorems 1.12, 1.13]{OSY93}, which concern super-primitive elements, and for noetherian domains the equivalence can be derived from \cite[Lemmas 1.2, 1.3]{OY88}, whose notion of anti-integrality agrees with ours by \cite[Remark 1.6]{OSY93}. The following valuation-theoretic proof needs no noetherian hypothesis, and over a Krull domain it identifies the ideals.

\begin{proposition}\label{YAMF5T23}
Let $R$ be a domain with field of fractions $K$. The following are equivalent:
\begin{enumerate}
\item $R$ is integrally closed.
\item every $u\in K$ is anti-integral over $R$.
\item $\Lambda_n(u)=L_u$ for every $u\in K$ and every $n\geq1$.
\end{enumerate}
If $R$ is a Krull domain, then moreover $L_u=R(-P(u))$ for every $u\in K$. In particular, if $R$ is integrally closed and $\sigma\neq\id$, then for every $\delta\in\Der_\sigma(R)$,
\begin{align*}
J_\delta=\bigoplus_{n\geq0}L_u(t-u)t^n,\qquad\gr J_\delta=\bigoplus_{n\geq1}L_u\,\tau^n.
\end{align*}
\end{proposition}

\begin{proof}
(2) and (3) are equivalent by Lemma \ref{YAMJAxvu}. If (3) holds and $u\in K$ satisfies a monic equation of degree $n$, then $1\in\Lambda_n(u)=L_u$, that is, $u\in R$. This proves (3)$\Rightarrow$(1).

Assume (1). Since $L_u=\Lambda_1(u)\subseteq\Lambda_n(u)$, it suffices to show $\Lambda_n(u)\subseteq L_u$. Let $0\neq a\in\Lambda_n(u)$, so that $au^n=-\sum_{i<n}a_iu^i$ with $a_i\in R$, and let $V$ be a valuation ring of $K$ containing $R$, with valuation $v$. We claim that $au\in V$. This is clear if $u\in V$. Otherwise $v(u)<0$. Suppose that $v(au)<0$, that is, $v(a)<-v(u)$. Then for $i<n$ with $a_i\neq0$,
\begin{align*}
v(au^n)=v(a)+nv(u)<(n-1)v(u)\leq iv(u)\leq v(a_iu^i).
\end{align*}
Thus $au^n$ is the unique term of minimal valuation in the vanishing sum $au^n+\sum_{i<n}a_iu^i$, which is impossible. This proves the claim. Since an integrally closed domain is the intersection of the valuation rings of its field of fractions containing it \cite[Chapter VI, Section 1, Number 3]{BourbakiAC}, we get $au\in R$, that is, $a\in L_u$.

If $R$ is a Krull domain, then $L_u=\{a\in R:v_\fp(a)+v_\fp(u)\geq0\ \forall\fp\in X^1(R)\}$ because $R=\bigcap_\fp R_\fp$, and since $v_\fp(a)\geq0$ this is $R(-P(u))$. The last assertion follows from Proposition \ref{YAM5mdCh}.
\end{proof}

The next example shows that the section ideal of an Ore extension can fail to be generated in degree one.

\begin{example}\label{YAMReVSg}
Return to Example \ref{YAMV7hcV}: $R=\kk[x^2,x^3]$, $\sigma(x)=-x$, $\delta=x(\id-\sigma)$, $u=x$. Here $L_u=(R:_Rx)=\fm=(x^2,x^3)$, whereas $u^2=x^2\in R$ gives $1\in\Lambda_2(u)$. Hence $\Lambda_n(u)=R$ for $n\geq2$, and $t^2-x^2\in J_\delta\setminus J^{(1)}$. Using the leading coefficients $1$ of the elements $(t^2-x^2)t^{n}$, induction on the degree shows that $J_\delta$ is generated as a right ideal by $x^2t-x^3$, $x^3t-x^4$ and $t^2-x^2$. The quotient $A/J_\delta\cong\kk[x]$ is the normalization of $R$.
\end{example}

When $R$ is noetherian the chain $\Lambda_1(u)\subseteq\Lambda_2(u)\subseteq\cdots$ stabilizes, and the next result bounds the degrees of generators in terms of this stabilization.

\begin{proposition}\label{YAMMCAYy}
Suppose that $\Lambda_n(u)=\Lambda_N(u)$ for all $n\geq N$. Then $J_\delta$ is generated as a right ideal by its elements of degree at most $N$. In particular, if $R$ is noetherian, $J_\delta$ is generated as a two-sided ideal by finitely many elements of degree at most $N$.
\end{proposition}

\begin{proof}
Let $J'$ be the right ideal generated by the elements of $J_\delta$ of degree at most $N$. We show by induction on $n$ that every $f\in J_\delta$ of degree $n$ lies in $J'$. For $n\leq N$ there is nothing to prove. Let $n>N$, and let $a$ be the leading coefficient of $f$. Since $a\in\Lambda_n(u)=\Lambda_N(u)$, Proposition \ref{YAMpCtMN}(1) gives $g\in J_\delta$ of degree $N$ with leading coefficient $a$. The element $gt^{n-N}\in J'$ has degree $n$ and leading coefficient $a$, so $f-gt^{n-N}\in J_\delta$ has smaller degree and lies in $J'$ by induction. If $R$ is noetherian, the chain stabilizes at some $N$. Moreover $J_\delta\cap F_NA$ is then a finitely generated left $R$-module, being a submodule of $F_NA\cong R^{N+1}$, and a finite set of generators of it generates $J_\delta$ as a two-sided ideal.
\end{proof}

In Example \ref{YAMReVSg} the chain stabilizes at $N=2$, in accordance with the generators found there. Proposition \ref{YAM5mdCh} is the case $N=1$, and there the converse also holds.

\begin{remark}
Let $N_{\mathrm{stab}}$ be the least $N$ with $\Lambda_n(u)=\Lambda_N(u)$ for all $n\geq N$, and $N_{\mathrm{gen}}$ the least $N$ such that $J_\delta$ is generated as a right ideal by its elements of degree at most $N$. Proposition \ref{YAMMCAYy} gives $N_{\mathrm{gen}}\leq N_{\mathrm{stab}}$, and Proposition \ref{YAM5mdCh} gives equality when either index is $1$. We do not know whether $N_{\mathrm{gen}}=N_{\mathrm{stab}}$ in general.
\end{remark}

We next determine when $J_\delta$ is principal.

\begin{lemma}\label{YAMZDYye}
The denominator ideal satisfies $\sigma(L_u)=L_u$.
\end{lemma}

\begin{proof}
For $a\in R$ we have $u\sigma(a)=ua-\delta(a)$ in $Q$, and $\delta(a)\in R$. Hence $ua\in R$ if and only if $u\sigma(a)\in R$, that is, $a\in L_u$ if and only if $\sigma(a)\in L_u$. Since $\sigma$ is bijective, $\sigma(L_u)=L_u$.
\end{proof}

\begin{proposition}\label{YAMHRw6C}
Let $R$ be a domain, and assume that $u$ is anti-integral. The following are equivalent:
\begin{enumerate}
\item $L_u$ is a principal ideal.
\item $J_\delta$ is principal as a left ideal.
\item $J_\delta$ is principal as a right ideal.
\item $J_\delta=Ay=yA$ for a normal element $y$ of degree one.
\end{enumerate}
In this case $y=a(t-u)$ with $L_u=aR$ is such an element, and $yr=\sigma(r)y$ for all $r\in R$. Any generator in (2) or (3) has degree one, and its leading coefficient generates $L_u$.
\end{proposition}

\begin{proof}
(1)$\Rightarrow$(4). Let $L_u=aR$ and $y=a(t-u)\in A$. By Lemma \ref{YAMPgyUS}(1), $yr=a\sigma(r)(t-u)=\sigma(r)y$ for $r\in R$, so $Ry=yR$. By Proposition \ref{YAM5mdCh}, $J_\delta=\sum_naR(t-u)t^n=\sum_nRyt^n=\sum_nyRt^n=yA$. Next, $t^ny$ has degree $n+1$ and leading coefficient $\sigma^n(a)$, which generates $\sigma^n(L_u)=L_u$ by Lemma \ref{YAMZDYye}. If $f\in J_\delta$ has degree $n+1$, its leading coefficient is $r\sigma^n(a)$ for some $r\in R$, and $f-rt^ny\in J_\delta$ has smaller degree. By induction, $J_\delta=Ay$. Hence $Ay=yA$, and $y$ is normal.

(4)$\Rightarrow$(2),(3) is clear. Suppose now that $J_\delta=Ay$ or $J_\delta=yA$. Since $A$ is a domain, degrees add, and the least degree of a nonzero element of $J_\delta$ is one (Lemma \ref{YAMPgyUS}(3)). Hence $\deg y=1$. Write $y=y_1t+y_0$. The elements of degree one of $Ay$ are the $ry$, $r\in R$, with leading coefficients $ry_1$. Those of $yA$ are the $yr$, with leading coefficients $y_1\sigma(r)$. In both cases $\lc_1(J_\delta)=y_1R$, and $\lc_1(J_\delta)=L_u$ by Proposition \ref{YAMpCtMN}(2). This proves (1) and the final assertion.
\end{proof}

For noetherian domains, the commutative counterpart of the equivalence of (1) with the principality of the ideal of relations is \cite[Proposition 1.3]{OSY93}, which relates principality of the kernel of $R[T]\to R[u]$ to that of the denominator ideal. What Proposition \ref{YAMHRw6C} adds is the equivalence of left and right principality in the noncommutative ring $A$, and the normality of the generator.

\begin{corollary}\label{YAMRS7aw}
Let $R$ be a Krull domain and $\sigma\neq\id$. Then $J_\delta$ is principal as a left ideal if and only if it is principal as a right ideal, if and only if the class of the polar divisor $P(u_\delta)$ in $\Cl(R)$ is zero. If $R$ is factorial, $J_\delta$ is always generated by a normal element of degree one.
\end{corollary}

\begin{proof}
By Proposition \ref{YAMF5T23}, $u$ is anti-integral, so Proposition \ref{YAMHRw6C} applies, and $L_u=R(-P(u))$ is principal if and only if $[P(u)]=0$ in $\Cl(R)$.
\end{proof}

\begin{example}\label{YAMejT3v}
In Example \ref{YAMJx7mr}, $L_u=R(-[\fp_1])=\fp_1=(a,b)$, which is not principal: its class generates $\Cl(R)\cong\ZZ/2$. Equivalently, $\fp_1/\fm\fp_1$ is two-dimensional, where $\fm=(a,b,c)$. Hence
\begin{align*}
J_\delta=A(at-b)+A(bt-c)=(at-b)A+(bt-c)A
\end{align*}
is principal neither as a left nor as a right ideal. The right-hand description follows from Proposition \ref{YAM5mdCh}. For the left-hand one, $t^n(at-b)$ and $t^n(bt-c)$ have degree $n+1$ and leading coefficients $q^{2n}a$ and $q^nb$, which generate $L_u=\Lambda_{n+1}(u)$, and induction on the degree gives $J_\delta=A(at-b)+A(bt-c)$. The quotient is $A/J_\delta\cong R[b/a]=\kk[a,T]$ with $T=b/a$, since $b=aT$, $c=aT^2$, and $a$ and $T$ are algebraically independent in $K=\kk(a,b)$. With $\deg a=\deg b=\deg c=1$ and $\deg t=0$, the derivation $\delta$ is homogeneous of degree $0$, and both generators of $J_\delta$ are homogeneous. Thus the homogeneous ideal $J_\delta$, which obstructs graded simplicity by Proposition \ref{YAMkEVbK}, is not generated by a single normal element.
\end{example}

\begin{example}\label{YAM4UqTS}
Let $B$ be a commutative domain, $0\neq h\in B$, $q\in\kk^\times\setminus\{1\}$ (with $\kk\subseteq B$), $R=B[x]$, $\sigma|_B=\id$, $\sigma(x)=qx$, and let $\delta$ be the $\sigma$-derivation with $\delta|_B=0$ and $\delta(x)=(q-1)h$. Then $A=R[t;\sigma,\delta]$ is the algebra with relation $tx-qxt=(q-1)h$. The representative is $u=\delta(x)/(x-qx)=-h/x$. Since $x$ is prime in $B[x]$ and $h\notin xB[x]$, an equation $au^n\in R[u]_{\leq n-1}$ gives, after multiplication by $x^n$, $a(-h)^n\in xB[x]$, hence $a\in xR$. Therefore $\Lambda_n(u)=xR$ for all $n$, $u$ is anti-integral, and by Proposition \ref{YAMHRw6C}
\begin{align*}
J_\delta=wA=Aw,\qquad w=x(t-u)=h+xt,
\end{align*}
with $A/J_\delta\cong B[x,h/x]\cong B[x,T]/(xT+h)$. One checks directly that $wx=qxw$ and $tw=qwt$. This normal element governs Section \ref{YAMp7eC6}.
\end{example}

\begin{proposition}\label{YAMkEVbK}
Let $R$ be graded by an abelian group $\Gamma$, let $\sigma$ preserve degrees and $\delta$ be homogeneous of degree $\gamma$, and grade $A$ by \eqref{YAMfb8sN}. If $I_\sigma$ contains a homogeneous regular element, then $J_\delta$ is a nonzero proper homogeneous ideal, and $A$ is not graded simple.
\end{proposition}

\begin{proof}
Choose the regular element $c$ homogeneous. By Proposition \ref{YAMZq6ym}, $u$ is homogeneous of degree $\gamma$ in the graded ring $S_h^{-1}R$, so $\varepsilon_\delta\colon A\to S_h^{-1}R$ is a homomorphism of graded rings: it maps $rt^i$ to $ru^i$, of degree $\deg r+i\gamma$. The kernel of a graded homomorphism is homogeneous, and $J_\delta$ is nonzero and proper by Lemma \ref{YAMPgyUS}.
\end{proof}

\begin{corollary}\label{YAM2pHMy}
Let $R$ be a commutative domain graded by an abelian group, $\sigma\neq\id$ a degree-preserving automorphism and $\delta$ a homogeneous $\sigma$-derivation. Then $R[t;\sigma,\delta]$ is not graded simple. If moreover $u$ is anti-integral (for instance, if $R$ is integrally closed) and $L_u$ is generated by a homogeneous element $a$, then $J_\delta$ is generated, on either side, by the homogeneous normal element $a(t-u)$ of degree $\deg a+\gamma$.
\end{corollary}

\begin{proof}
Some homogeneous $b$ satisfies $b\neq\sigma(b)$, since otherwise $\sigma=\id$. Then $b-\sigma(b)$ is a nonzero homogeneous element of $I_\sigma$, hence regular, and Proposition \ref{YAMkEVbK} applies. The second assertion follows from Proposition \ref{YAMHRw6C}, since $u$ is homogeneous of degree $\gamma$.
\end{proof}

In \cite{AMore}, we characterized graded simplicity of $R[t;\sigma,\delta]$ over a graded simple $R$ by the absence of homogeneous normal elements of positive degree that are monic. Corollary \ref{YAM2pHMy} shows that for commutative graded domains and $\sigma\neq\id$ the answer is always negative, and the section ideal provides an explicit homogeneous ideal. Its generator need not be monic, and need not exist at all (Example \ref{YAMejT3v}).

\begin{proof}[\normalfont\bfseries Proof of Theorem \ref{YAMp3mgK}]
Part (1) is Proposition \ref{YAMRViSd}(2) and (3). The first assertion of part (2) is Proposition \ref{YAMpCtMN}(1). The characterization by anti-integrality is Proposition \ref{YAM5mdCh}, and the case of integrally closed domains is Proposition \ref{YAMF5T23}. Part (3) is Corollary \ref{YAMRS7aw}, together with Proposition \ref{YAMHRw6C} for the normal generator. Part (4) is Proposition \ref{YAMkEVbK}.
\end{proof}

\section{Quantized Weyl algebras at roots of unity}\label{YAMp7eC6}

In this section, we compute the generic algebra of an Ore extension whose twist has finite order, and then the center, the Brauer class, the Poisson bracket and the simple modules of the quantized Weyl algebras $A_B(\zeta)$. We prove Theorems \ref{YAM7Mpzm}, \ref{YAMMTxbz} and \ref{YAMSePzm}.

We use the following standard material on central simple and Azumaya algebras \cite[Chapters 2, 6, 7]{GS}, \cite[Chapter 1]{Jacobson}, \cite{AG}, \cite[Chapter III]{KO}. For a cyclic extension $L/F$ of degree $m$ with $\operatorname{Gal}(L/F)=\langle\sigma\rangle$ and $b\in F^\times$, the cyclic algebra $(L/F,\sigma,b)=\bigoplus_{i<m}Ls^i$, with $s\lambda=\sigma(\lambda)s$ and $s^m=b$, is central simple of degree $m$. It is split if and only if $b\in N_{L/F}(L^\times)$, and
\begin{align}\label{YAMx92aA}
[(L/F,\sigma,b)]+[(L/F,\sigma,b')]=[(L/F,\sigma,bb')]\quad\text{in }\Br(F).
\end{align}
If $\zeta\in F$ is a primitive $\ell$-th root of unity and $a,b\in F^\times$, the symbol algebra $(a,b)_\zeta$ is generated by $X,W$ with
\begin{align*}
X^\ell=a,\qquad W^\ell=b,\qquad WX=\zeta XW.
\end{align*}
It is central simple of degree $\ell$, its class is bimultiplicative, and it is split if $a\in F^{\times\ell}$. For a discrete valuation $v$ of $F$ whose residue field $\kappa$ has characteristic prime to $\ell$, with $\zeta$ in the valuation ring, the residue $\partial_v\colon\Br(F)[\ell]\to H^1(\kappa,\ZZ/\ell)\cong\kappa^\times/\kappa^{\times\ell}$, where the last isomorphism is the Kummer isomorphism defined by $\zeta$, is given on symbols by
\begin{align}\label{YAMFnR9k}
\partial_v\bigl((a,b)_\zeta\bigr)=\Bigl[(-1)^{v(a)v(b)}\,\overline{a^{v(b)}b^{-v(a)}}\Bigr].
\end{align}
More generally, the residue is defined on every class whose period is invertible in $\kappa$, with values in $H^1(\kappa,\QQ/\ZZ)$, and classes coming from $\Br(\mathcal O_v)$ have zero residue. For an unramified character $\chi$ of order $m$ prime to the residue characteristic, $\partial_v[(\chi,b)]=v(b)\,\bar\chi$. The two formulas are compatible, since $(a,b)_\zeta$ is the cyclic algebra $(\chi_a,b)$ of the Kummer character $\chi_a$ of $a$, with $\chi_a(\tau)=k$ when $\tau(a^{1/\ell})=\zeta^ka^{1/\ell}$.

Let $Z$ be a commutative ring and $A$ a $Z$-algebra which is finitely generated projective and faithful as a $Z$-module. Then $A$ is Azumaya if $A\otimes_ZA^{\mathrm{op}}\to\End_Z(A)$ is bijective, equivalently if $A\otimes_Z\bar\kappa$ is a matrix algebra for every homomorphism $Z\to\bar\kappa$ to an algebraically closed field. The Azumaya locus, the set of $\fp\in\Spec Z$ with $A_\fp$ Azumaya over $Z_\fp$, is open. We shall use two consequences. If $A$ is Azumaya, then $A/\fm A$ has no nonzero nilpotent ideal for every maximal ideal $\fm$, and if $A$ has rank $N^2$, then $A\otimes_Z\bar\kappa$ has no simple module of dimension less than $N$.

If $A$ is free over $Z$ with basis $b_1,\dots,b_N$ and $\tau\colon A\to Z$ is $Z$-linear, the discriminant $\disc_\tau(A/Z)=\det(\tau(b_ib_j))$ is defined up to the square of a unit. When $A$ is generically central simple of degree $N'$ with $N'\in Z^\times$, we put $\trd=N'^{-1}\Tr_{A/Z}$, which is the reduced trace on the Azumaya locus.

Let $R$ be a commutative domain with field of fractions $K$, $\sigma\in\Aut(R)$, $\delta\in\Der_\sigma(R)$, and $A=R[t;\sigma,\delta]$. The ring $A$ is a left and right Ore domain, and its quotient division ring $Q(A)$ coincides with that of $K[t;\sigma,\delta]$. Indeed, the ring $K[t;\sigma,\delta]$, with $\sigma,\delta$ extended to $K$, has a left and right division algorithm. It is therefore a left and right principal ideal domain, hence an Ore domain, with quotient division ring $D$. Every element of $D$ has the form $f^{-1}g$ with $f,g\in K[t;\sigma,\delta]$. Writing the coefficients of $f$ and $g$ on the left over a common denominator, $f=r^{-1}f'$ and $g=r'^{-1}g'$ with $r,r'\in R\setminus\{0\}$ and $f',g'\in A$, we get $f^{-1}g=f'^{-1}rr'^{-1}g'=(r'f')^{-1}(rg')$, since $r$ and $r'$ commute. Hence every element of $D$ is a left fraction of elements of $A$, and $A$ is left Ore with $Q(A)=D$. Since $A=\bigoplus_it^iR$, the same argument with right coefficients gives the right Ore condition.

\begin{proposition}\label{YAMMh5cq}
Assume that $\sigma$ has finite order $m\geq2$, and put $F=K^\sigma$, $u=u_\delta$ and $s=t-u$. Then $z=s^m$ is central and transcendental over $K$, and
\begin{align*}
Q(A)=\bigoplus_{i=0}^{m-1}K(z)s^i\cong\bigl(K(z)/F(z),\sigma,z\bigr).
\end{align*}
This is a central division algebra over $F(z)$ of degree, index and period $m$. If $m$ is invertible in $F$, its residues at the $z$-adic valuation and at the valuation at infinity of $F(z)$ are $\chi_\sigma$ and $-\chi_\sigma$, where $\chi_\sigma\in H^1(F,\ZZ/m)$ is the character of $K/F$ sending $\sigma$ to $1$.
\end{proposition}

\begin{proof}
By Lemma \ref{YAMPgyUS}(1), $K[t;\sigma,\delta]=K[s;\sigma]$, and $s^mk=\sigma^m(k)s^m=ks^m$ for $k\in K$, so $z=s^m$ is central. It is transcendental over $K$ by degree considerations. The extension $K/F$ is cyclic Galois of degree $m$ with group generated by $\sigma$, by Artin's theorem. The ring $K[s;\sigma]$ is free over $K[z]$ with basis $1,s,\dots,s^{m-1}$. Localizing at the central set $F[z]\setminus\{0\}$ and using $K\otimes_FF(z)=K(z)$, which holds because $K/F$ is finite, we obtain the algebra $\Delta=\bigoplus_{i<m}K(z)s^i$ with $sk=\sigma(k)s$ and $s^m=z$. This is the cyclic algebra $(K(z)/F(z),\sigma,z)$, a central simple $F(z)$-algebra of degree $m$. Being a central localization of a domain, it is a domain. Being finite-dimensional, it is a division algebra. Since $K[s;\sigma]\subseteq \Delta\subseteq Q(K[s;\sigma])$, the preceding paragraph gives $\Delta=Q(A)$. The index is $m$ because $\Delta$ is a division algebra.

For the period, let $v$ be the $z$-adic valuation of $F(z)$. Its extension to the field $K(z)$ is again $z$-adic and is invariant under $\operatorname{Gal}(K(z)/F(z))$, which acts on coefficients. Hence $v(N(x))=mv(x)$ for every $x\in K(z)^\times$, where $N$ is the norm. By \eqref{YAMx92aA}, the class $j[\Delta]$ is represented by $(K(z)/F(z),\sigma,z^j)$, which splits only if $z^j$ is a norm, that is, only if $m$ divides $j$. Hence the period is $m$. If $m$ is invertible, the character $\chi_\sigma$ is unramified at $v$ and at the valuation $v_\infty$ at infinity, with residue character $\chi_\sigma$ in both cases. Since $v(z)=1$ and $v_\infty(z)=-1$, the formula $\partial_v[(\chi,b)]=v(b)\bar\chi$ recalled above gives the residues.
\end{proof}

Proposition \ref{YAMMh5cq} is classical in substance (compare \cite[Section 1.4]{Jacobson}). What the section coordinate adds is that the presentation is obtained from $A$ by the single substitution $s=t-u$. The degree of the cyclic algebra does not see the fixed divisor $D_\sigma$: even if every $\sigma$-derivation is inner, the class ramifies along $z=0$.

To obtain an integral model, recall that a commutative ring $E$ with a finite group $G$ of automorphisms is a \emph{Galois extension} of $E^G$ with group $G$ in the sense of Chase, Harrison and Rosenberg if, for every $g\neq1$ and every maximal ideal $\fm$ of $E$, there is $r\in E$ with $g(r)-r\notin\fm$, that is, $I_gE=E$ for $g\neq1$. A Galois extension is finitely generated projective and faithfully flat over $E^G$, and $E$ is Galois over $E^G$ if and only if the map $E\otimes_{E^G}E\to\prod_{g\in G}E$, $a\otimes b\mapsto(g(a)b)_g$, is bijective \cite[Theorem 1.3]{CHR}. Projectivity and faithful flatness alone do not suffice: $\kk[x]$ with $x\mapsto-x$, $\operatorname{char}\kk\neq2$, is free over $\kk[x^2]$, but $I_\sigma=x\kk[x]$.

\begin{proposition}\label{YAMDwYHP}
Let $R$ be a commutative ring (not necessarily a domain), $\sigma\in\Aut(R)$ of order $m\geq2$, $G=\langle\sigma\rangle$ and $\delta\in\Der_\sigma(R)$. Let $S\subseteq R^G$ be a multiplicative set of regular elements such that $I_{\sigma^k}S^{-1}R=S^{-1}R$ for $1\leq k<m$. Put $R_S=S^{-1}R$, so that $R_S^G=S^{-1}R^G$. Then $I_\sigma$ contains an element of $S$, so that $u=u_\delta$ is defined, and $u\in R_S$. Put $s=t-u$. Then:
\begin{enumerate}
\item $S$ is central in $A$, $S^{-1}A=R_S[s;\sigma]$, and $z=s^m$ is central.
\item the skew Laurent polynomial ring $R_S[s^{\pm1};\sigma]=R_S[s;\sigma][z^{-1}]$ is an Azumaya algebra of rank $m^2$ over $R_S^G[z^{\pm1}]$, and $R_S\otimes_{R_S^G}R_S[s^{\pm1};\sigma]\cong M_m(R_S[z^{\pm1}])$.
\item if $R_S\neq0$, then $R_S[s;\sigma]$ is not Azumaya over $R_S^G[z]$ at any prime containing $z$.
\end{enumerate}
\end{proposition}

\begin{proof}
Since $I_\sigma R_S=R_S$, we can write $1=\sum_k(r_k/c_k)b_k$ with $b_k\in I_\sigma$, $r_k\in R$ and $c_k\in S$. Multiplying by $c=\prod_kc_k$, which is regular, gives $c\in I_\sigma$. By Proposition \ref{YAMW3edE}, $uI_\sigma\subseteq R$, so $uc\in R$ and $u=(uc)/c\in R_S$. The condition on $I_{\sigma^k}$ is needed for every $k<m$, and not only for $k=1$: on $\kk[x]\times\kk[x]$, $\operatorname{char}\kk\neq2$, the automorphism $\sigma(f,g)=(g(x),f(-x))$ of order $4$ satisfies $I_\sigma=(1)$, whereas $\sigma^2$ fixes the points $x=0$.

(1) For $r\in R^G$ we have $\delta(r)=u(r-\sigma(r))=0$, so $tr=rt$, and $S$ is central. Localizing gives $R_S[t;\sigma,\delta]$, and $u\in R_S$ allows the change of variable $s=t-u$ (Corollary \ref{YAMGv8Z7}(1)), after which $\delta$ becomes $0$. As in Proposition \ref{YAMMh5cq}, $z=s^m$ is central.

(2) By hypothesis $R_S$ is a Galois extension of $R_S^G$ with group $G$. In particular $R_S$ is finitely generated projective over $R_S^G$, so $R_S[s^{\pm1};\sigma]=\bigoplus_{i<m}R_S[z^{\pm1}]s^i$ is finitely generated projective over $R_S^G[z^{\pm1}]$. Base change along $R_S^G\to R_S$, acting on the second factor, gives $R_S\otimes_{R_S^G}R_S[s^{\pm1};\sigma]=\bigoplus_{i<m}P[z^{\pm1}]s^i$ with $P=R_S\otimes_{R_S^G}R_S$ and $s(a\otimes b)s^{-1}=\sigma(a)\otimes b$. Under the isomorphism $P\cong\prod_{g\in G}R_S$, $a\otimes b\mapsto(g(a)b)_g$, the automorphism $\sigma\otimes1$ permutes the factors: it maps the primitive idempotent $\epsilon_h$ to $\epsilon_{h\sigma^{-1}}$. Put $e_j=\epsilon_{\sigma^{-j}}$ for $j\in\ZZ/m$. Then $se_js^{-1}=e_{j+1}$, and the $e_j$ are orthogonal idempotents with sum $1$. The elements
\begin{align*}
E_{ij}=e_i\,s^{i-j}\,e_j\qquad(0\leq i,j<m),
\end{align*}
where negative powers of $s$ make sense because $s^m=z$ is invertible, satisfy $E_{ij}E_{kl}=\delta_{jk}E_{il}$ and $\sum_iE_{ii}=1$. Indeed, $e_js^{k-l}e_l=s^{k-l}e_{l}$ when $j=k$ and the product vanishes otherwise. Hence $R_S\otimes_{R_S^G}R_S[s^{\pm1};\sigma]\cong M_m(e_0(R_S\otimes_{R_S^G}R_S[s^{\pm1};\sigma])e_0)$. Since $e_0s^ie_0=s^ie_{-i}e_0=0$ for $i\not\equiv0\pmod m$, the corner is $e_0P[z^{\pm1}]\cong R_S[z^{\pm1}]$. Thus $R_S\otimes_{R_S^G}R_S[s^{\pm1};\sigma]\cong M_m(R_S[z^{\pm1}])$ is Azumaya over $R_S[z^{\pm1}]$. Since $R_S$ is faithfully flat over $R_S^G$, $R_S[s^{\pm1};\sigma]$ is Azumaya over $R_S^G[z^{\pm1}]$ \cite[Chapter III]{KO}.

(3) Let $\fP\supseteq(z)$ be a prime of $R_S^G[z]$ with residue field $\kappa$. In $R_S[s;\sigma]\otimes_{R_S^G[z]}\kappa=\bigoplus_{i<m}(R_S\otimes_{R_S^G}\kappa)s^i$, which is nonzero by faithful flatness, the element $s$ is normal, since $sr=\sigma(r)s$, and $s^m=0$. Hence it generates a nonzero nilpotent ideal, and the fiber is not central simple.
\end{proof}

\begin{remark}
On $R_S$ the section ideal is $J_\delta R_S[s;\sigma]=sR_S[s;\sigma]$, and its contraction to $R_S^G[z]$ is $zR_S^G[z]$. Hence, over the Galois locus, the zero set of the section ideal, the ramification divisor $z=0$ of the cyclic class, and the non-Azumaya locus of $R_S[s;\sigma]$ all coincide.
\end{remark}

\begin{example}
In Example \ref{YAM4UqTS}, take $q=\zeta$ a primitive $\ell$-th root of unity, so that $\sigma$ has order $\ell$, and $S=\{x^{k\ell}:k\geq0\}$. Then $R_S=B[x^{\pm1}]$, $R_S^G=B[U^{\pm1}]$ with $U=x^\ell$, and $I_{\sigma^k}R_S\ni(1-\zeta^k)x$ is the unit ideal. Moreover $s=t+h/x=x^{-1}w$. Using $wx^{-1}=\zeta^{-1}x^{-1}w$ one finds $(x^{-1}w)^\ell=\zeta^{-\ell(\ell-1)/2}x^{-\ell}w^\ell$, and $\zeta^{-\ell(\ell-1)/2}=(-1)^{\ell-1}$. Hence
\begin{align*}
z=s^\ell=(-1)^{\ell-1}U^{-1}w^\ell.
\end{align*}
By Lemma \ref{YAMGvZb4} below, $w^\ell=H=h^\ell-(-1)^\ell UV$ with $V=t^\ell$. So on $U\neq0$, the zero locus of $z$ is the divisor $H=0$ studied below. Proposition \ref{YAMDwYHP} gives the Azumaya property only where $U$ is invertible. Corollary \ref{YAMjSmtN} shows that it extends to the points with $U=0$ and $H\neq0$, where $\sigma$ no longer acts freely. This is why we keep the integral Ore extension rather than its generic cyclic algebra.
\end{example}

\begin{remark}\label{YAMq8Lr2}
Let $R$ be a commutative ring such that $I_\sigma$ contains a regular element, suppose that $\sigma$ has finite order $m$, and let $a\in L_u$. The element $y=a(t-u)\in A$ satisfies
\begin{align*}
y^m=N_\sigma(a)(t-u)^m,\qquad N_\sigma(a)=\prod_{j=0}^{m-1}\sigma^j(a)\in R^\sigma,
\end{align*}
and it is central in $A$. Indeed, put $s=t-u$ in $Q[t;\sigma,\delta_Q]=Q[s;\sigma]$. By Lemma \ref{YAMPgyUS}(1), $sb=\sigma(b)s$ for $b\in Q$, which gives the formula by induction on $m$. The element $s^m$ commutes with $Q$ and with $s$, and so does the $\sigma$-invariant element $N_\sigma(a)$. Hence $y^m$ is central in $Q[s;\sigma]$, which contains $A$. In particular, if $J_\delta=Ay=yA$ as in Proposition \ref{YAMHRw6C}, the $m$-th power of the normal generator is central. In the preceding example, $a=x$ gives $y=w$ and $N_\sigma(x)=\zeta^{\ell(\ell-1)/2}U=(-1)^{\ell-1}U$, so that $w^\ell=(-1)^{\ell-1}Uz$, in accordance with the formula found there.
\end{remark}

For noncommutative coefficients the same mechanism applies. Let $D$ be a central division algebra over a field $K$, and let $\sigma\in\Aut(D)$ restrict to an automorphism of order $m\geq2$ of $K$, with fixed field $F$. Applying a $\sigma$-derivation $\delta$ of $D$ to the identity $br=rb$, where $b\in K$ and $\sigma(b)\neq b$, shows that $\delta$ is inner, so that $D[t;\sigma,\delta]=D[s;\sigma]$ with $s=t-u$ for some $u\in D$. Hanke, building on Tignol's product theorem for generalized crossed products, shows that the quotient division ring of $D[s;\sigma]$ has center $F(z)$, where $z=a^{-1}s^m$ for a suitable $a\in D^\times$, and that its Brauer class is the sum of a class coming from $\Br(F)$ and of the cyclic class $[(K(z)/F(z),\sigma,z)]$ \cite[Chapter 3, Theorem 1.20, Lemma 2.1, Theorem 2.2, Remark 2.8]{Hanke}.

From now on, $\kk$ is a field, $\ell\geq2$ an integer, and $\zeta\in\kk$ a primitive $\ell$-th root of unity. In particular $\ell$ is invertible in $\kk$. We fix a commutative $\kk$-algebra $B$, elements $h_1,\dots,h_n\in B$, and a skew-symmetric matrix $C=(c_{ij})\in M_n(\ZZ)$. No further assumption is needed up to Corollary \ref{YAMjSmtN}, nor in Proposition \ref{YAMscLGn}. Proposition \ref{YAMNANKG} assumes that $B$ is a domain and that the $h_i$ are nonzero. The assumptions needed for the logarithmic geometry are stated where they are used. For $a,b\in\ZZ^n$ we write $\langle a,b\rangle=a^{\mathsf T}Cb$, and $e_1,\dots,e_n$ for the standard basis of $\ZZ^n$. We write $\delta_{ij}$ for the Kronecker symbol.

\begin{proposition}\label{YAM3cZsA}
Let $\Lambda$ be a commutative $B$-algebra and $q\in\Lambda^\times$. There is a $\Lambda$-algebra $A_\Lambda(q)$ generated by $x_1,t_1,\dots,x_n,t_n$ subject to
\begin{align}\label{YAMEYGYS}
\begin{gathered}
t_ix_i=qx_it_i+(q-1)h_i,\\
x_ix_j=q^{c_{ij}}x_jx_i,\qquad t_it_j=q^{c_{ij}}t_jt_i,\qquad x_it_j=q^{-c_{ij}}t_jx_i\qquad(i\neq j),
\end{gathered}
\end{align}
which is an iterated Ore extension
\begin{align*}
\Lambda[x_1][t_1;\beta_1,d_1][x_2;\alpha_2]\cdots[t_n;\beta_n,d_n].
\end{align*} The ordered monomials $x_1^{a_1}t_1^{b_1}\cdots x_n^{a_n}t_n^{b_n}$ form a basis of $A_\Lambda(q)$ over $\Lambda$. If $\Lambda$ is a domain, $A_\Lambda(q)$ is a domain. For a homomorphism $\Lambda\to\Lambda'$, $A_{\Lambda'}(q)=\Lambda'\otimes_\Lambda A_\Lambda(q)$.
\end{proposition}

\begin{proof}
Give the generators the weights $\operatorname{wt}(x_j)=e_j$ and $\operatorname{wt}(t_j)=-e_j$. The relations \eqref{YAMEYGYS} are homogeneous. Suppose that $A'=A_{2k-2}$, generated by the first $k-1$ pairs, has been constructed as an iterated Ore extension with the stated basis, $\ZZ^n$-graded by weight with $\Lambda$ in degree $0$. Scaling homogeneous elements of weight $a$ by $q^{\langle e_k,a\rangle}$ is an automorphism $\alpha_k$ of $A'$, and $A_{2k-1}=A'[x_k;\alpha_k]$ realizes the relations of $x_k$ with the earlier generators. The ring $A_{2k-1}$ is $\ZZ^n\times\ZZ$-graded by (weight, degree in $x_k$). Let $\beta_k$ be the automorphism scaling an element of degree $(a,m)$ by $q^{-\langle e_k,a\rangle+m}$. Thus $\beta_k(y)=q^{-\langle e_k,\operatorname{wt}y\rangle}y$ for homogeneous $y\in A'$, and $\beta_k(x_k)=qx_k$. Note that $\beta_k\alpha_k=\id$ on $A'$. Define $d_k$ on $A_{2k-1}=\bigoplus_mA'x_k^m$ by
\begin{align*}
d_k(yx_k^m)=(q^m-1)h_k\,\beta_k(y)\,x_k^{m-1}.
\end{align*}
We check that $d_k$ is a $\beta_k$-derivation. For $a=yx_k^m$ and $b=y'x_k^{m'}$ with $y,y'\in A'$ homogeneous, $ab=y\alpha_k^m(y')x_k^{m+m'}$, so $d_k(ab)=(q^{m+m'}-1)h_k\beta_k(y)\beta_k\alpha_k^m(y')x_k^{m+m'-1}$. On the other hand, using $\beta_k\alpha_k=\id$ on $A'$ and the centrality of $h_k$,
\begin{align*}
\beta_k(a)d_k(b)+d_k(a)b
&=q^m(q^{m'}-1)h_k\beta_k(y)\alpha_k^{m}\beta_k(y')x_k^{m+m'-1}\\
&\quad+(q^m-1)h_k\beta_k(y)\alpha_k^{m-1}(y')x_k^{m+m'-1}\\
&=(q^{m+m'}-1)h_k\beta_k(y)\alpha_k^{m-1}(y')x_k^{m+m'-1},
\end{align*}
which agrees with $d_k(ab)$ because $\beta_k\alpha_k^m(y')=\alpha_k^{m-1}(y')$. Put $A_{2k}=A_{2k-1}[t_k;\beta_k,d_k]$. Its defining rule gives $t_kx_k=qx_kt_k+(q-1)h_k$, $t_ky=q^{-\langle e_k,\operatorname{wt}y\rangle}yt_k$ for $y\in A'$, which encodes the remaining relations of \eqref{YAMEYGYS}. Moreover $A_{2k}$ is again $\ZZ^n$-graded by weight. After $n$ steps we obtain $A_\Lambda(q)=A_{2n}$ with the ordered monomial basis. That it is presented by \eqref{YAMEYGYS} follows because the relations allow every word to be rewritten as a combination of ordered monomials. If $\Lambda$ is a domain, iterated Ore extensions by automorphisms preserve the domain property. Base change follows from the basis.
\end{proof}

Let $q$ be an indeterminate. We write $\cA=A_{B[q^{\pm1}]}(q)$ for the generic family, and
\begin{align*}
A=A_B(\zeta)=\cA/(q-\zeta)\cA
\end{align*}
for its specialization at $\zeta$, the main object of the rest of this section. For $n=1$ we drop the indices. We put
\begin{align*}
w_i=h_i+x_it_i,\qquad U_i=x_i^\ell,\qquad V_i=t_i^\ell,\qquad H_i=h_i^\ell-(-1)^\ell U_iV_i.
\end{align*}
If $B$ is a domain and $h_i\neq0$, then $w_i$ generates the section ideal of the $i$-th rank-one factor by Example \ref{YAM4UqTS}. Without these hypotheses this can fail. For $R=B[x]$, $\sigma(x)=\zeta x$ and $u=-h/x$, one finds $L_u=xR+\operatorname{Ann}_B(h)R$. If $h=0$, the section ideal of $R[t;\sigma]$ is generated by $t$, whereas $w=xt$ generates a strictly smaller ideal. If $B=\kk[\varepsilon]/(\varepsilon^2)$ and $h=\varepsilon$, then $u^2=0$, so $\Lambda_2(u)=R\neq L_u$, and $u$ is not anti-integral.

\begin{lemma}\label{YAMGvZb4}
In $\cA$ the following hold.
\begin{enumerate}
\item $w_ix_i=qx_iw_i$ and $t_iw_i=qw_it_i$, and $w_i$ commutes with $x_j$, $t_j$, $w_j$ for $j\neq i$.
\item For $m\geq1$, $t_ix_i^m=q^mx_i^mt_i+(q^m-1)h_ix_i^{m-1}$ and $t_i^mx_i=q^mx_it_i^m+(q^m-1)h_it_i^{m-1}$.
\item For $m\geq1$,
\begin{align*}
x_i^mt_i^m=\prod_{k=0}^{m-1}(q^{-k}w_i-h_i),\qquad t_i^mx_i^m=\prod_{k=1}^{m}(q^{k}w_i-h_i).
\end{align*}
\end{enumerate}
In $A$, the elements $U_i$ and $V_i$ are central, and $w_i^\ell=H_i$.
\end{lemma}

\begin{proof}
(1) $w_ix_i=h_ix_i+x_i(qx_it_i+(q-1)h_i)=qx_i(h_i+x_it_i)$, and similarly $t_iw_i=h_it_i+(qx_it_i+(q-1)h_i)t_i=q(h_i+x_it_i)t_i$. For $j\neq i$, the element $x_it_i$ has weight $0$, so it commutes with every generator of the $j$-th pair, and $w_i$ commutes with $w_j$. (2) follows by induction on $m$ from \eqref{YAMEYGYS}. (3) We have $x_it_i=w_i-h_i$ and, by (1), $x_if(w_i)=f(q^{-1}w_i)x_i$. Hence $x_i^{m+1}t_i^{m+1}=x_i(x_i^mt_i^m)t_i=P_m(q^{-1}w_i)(w_i-h_i)$ if $x_i^mt_i^m=P_m(w_i)$, which proves the first formula by induction. The second follows in the same way from $t_ix_i=qw_i-h_i$ and $t_if(w_i)=f(qw_i)t_i$. At $q=\zeta$, part (2) with $m=\ell$ shows that $U_i$ commutes with $t_i$ and $V_i$ with $x_i$. For $j\neq i$, $U_i$ commutes with $x_j$ and $t_j$ because $\zeta^{\pm\ell c_{ij}}=1$. Finally, $\prod_{k=0}^{\ell-1}(\zeta^{-k}W-h)=(-1)^\ell(h^\ell-W^\ell)$ in $B[W]$, so (3) gives $U_iV_i=(-1)^\ell(h_i^\ell-w_i^\ell)$, that is, $w_i^\ell=H_i$.
\end{proof}

\begin{proposition}\label{YAMePsVg}
The center of $A$ is $Z=B[U_1,V_1,\dots,U_n,V_n]$, a polynomial ring over $B$ in $2n$ variables, and $A$ is free over $Z$ with basis the ordered monomials $x_1^{a_1}t_1^{b_1}\cdots x_n^{a_n}t_n^{b_n}$ with $0\leq a_i,b_i<\ell$.
\end{proposition}

\begin{proof}
Since $U_i,V_i$ are central, each ordered monomial is the product of a monomial in the $U_i,V_i$ with a reduced monomial (exponents $<\ell$). The basis of Proposition \ref{YAM3cZsA} therefore shows that the $U_i,V_i$ are algebraically independent over $B$, and that $A$ is free over $Z$ with the stated basis $\mathcal B$. In particular $Z\subseteq Z(A)$.

Let $Z'=Z[(U_1\cdots U_nH_1\cdots H_n)^{-1}]$ and $A'=Z'\otimes_ZA$. The variables $U_i$ are regular in $Z$, and so are the $H_i$. Indeed, if $fH_i=0$ with $f\neq0$, the coefficient of the highest power of $U_i$ in $fH_i$ is $-(-1)^\ell V_i$ times the leading coefficient of $f$ in $U_i$, which is nonzero. Since $A$ is free over $Z$, $A\subseteq A'$. In $A'$ the elements $x_i$ and $w_i$ are invertible, with $x_i^{-1}=U_i^{-1}x_i^{\ell-1}$ and $w_i^{-1}=H_i^{-1}w_i^{\ell-1}$. Since $t_i=x_i^{-1}(w_i-h_i)$, the element $t_i^b$ is $x_i^{-b}$ times a polynomial in $w_i$ of degree $b$ with leading coefficient a power of $\zeta$. Hence the monomials $m_{(a,b)}=x_1^{a_1}w_1^{b_1}\cdots x_n^{a_n}w_n^{b_n}$, $0\leq a_i,b_i<\ell$, form a basis of $A'$ over $Z'$. By \eqref{YAMEYGYS} and Lemma \ref{YAMGvZb4}(1), for every generator $g\in\{x_j,w_j\}$ we have $gm_{(a,b)}g^{-1}=\zeta^{\varepsilon(\deg g,(a,b))}m_{(a,b)}$. Here $\varepsilon$ is the alternating form on $\ZZ^{2n}$ with matrix
\begin{align*}
\begin{pmatrix}C&-I_n\\ I_n&0\end{pmatrix}
\end{align*}
in the basis $(\deg x_1,\dots,\deg x_n,\deg w_1,\dots,\deg w_n)$. This matrix has determinant $1$, so $\varepsilon$ is nondegenerate modulo $\ell$. Let $\sum\lambda_{(a,b)}m_{(a,b)}$ be central, with $\lambda_{(a,b)}\in Z'$. Conjugating by the generators gives $(\zeta^{k}-1)\lambda_{(a,b)}=0$ whenever $\varepsilon(\cdot,(a,b))\not\equiv0$. Since $\zeta^k-1\in\kk^\times$ for $k\not\equiv0\pmod\ell$, only $\lambda_{(0,0)}$ can be nonzero. Hence $Z(A')=Z'$. Now let $f\in Z(A)$. Then $f\in Z(A')=Z'$, so $f=\lambda\cdot1$ with $\lambda\in Z'$. Since $1\in\mathcal B$ and $\mathcal B$ is also a $Z'$-basis of $A'$, comparing with the expansion of $f$ in $\mathcal B$ over $Z$ gives $\lambda\in Z$.
\end{proof}

We first treat a single pair over an arbitrary base. For a commutative $\kk$-algebra $\Lambda$ and $c,\alpha,\beta\in\Lambda$ put
\begin{align*}
W_\Lambda(c;\alpha,\beta)=\Lambda\langle X,T\rangle\big/\bigl(TX-\zeta XT-(\zeta-1)c,\ X^\ell-\alpha,\ T^\ell-\beta\bigr),
\end{align*}
and $\eta=c^\ell-(-1)^\ell\alpha\beta$.

\begin{proposition}\label{YAMdf8s7}
$W=W_\Lambda(c;\alpha,\beta)$ is free over $\Lambda$ with basis $X^aT^b$, $0\leq a,b<\ell$. The element $w=c+XT$ satisfies $wX=\zeta Xw$, $Tw=\zeta wT$ and $w^\ell=\eta$. The algebra $W$ is Azumaya over $\Lambda$ if and only if $\eta\in\Lambda^\times$. If $\Lambda$ is an algebraically closed field, then $W\cong M_\ell(\Lambda)$ when $\eta\neq0$, whereas $wW$ is a nonzero nilpotent ideal when $\eta=0$.
\end{proposition}

\begin{proof}
Let $A_1=A_{\Lambda}(\zeta)$ for $n=1$ and $h=c$. By Lemma \ref{YAMGvZb4} and the proof of Proposition \ref{YAMePsVg}, which uses no hypothesis on $\Lambda$ for the freeness statement, $A_1$ is free over $\Lambda[U,V]$ with basis $x^at^b$, $a,b<\ell$. Since $W=A_1\otimes_{\Lambda[U,V]}\Lambda$ along $U\mapsto\alpha$, $V\mapsto\beta$, the first two assertions follow from Lemma \ref{YAMGvZb4}.

Since $W$ is free of rank $\ell^2$, it is Azumaya if and only if all its fibers at maximal ideals are central simple, and this can be tested over an algebraic closure. It therefore suffices to prove the last assertion, for an algebraically closed field $\Omega=\Lambda$. Suppose $\eta\neq0$. If $\alpha\neq0$, then $X$ is invertible and $T=X^{-1}(w-c)$, so $W$ is generated by $X$ and $w$, with $X^\ell=\alpha$, $w^\ell=\eta$ and $wX=\zeta Xw$. It is thus a quotient of the symbol algebra $(\alpha,\eta)_\zeta$, which is simple of dimension $\ell^2$ and split over $\Omega$. Comparing dimensions, $W\cong M_\ell(\Omega)$. The case $\beta\neq0$ is symmetric, using $T$ and $w$ and the relation $Tw=\zeta wT$. If $\alpha=\beta=0$, then $\eta=c^\ell$ and $c\neq0$. On $\Omega^\ell$ with basis $e_0,\dots,e_{\ell-1}$ let
\begin{gather*}
Xe_i=e_{i+1}\ (i<\ell-1),\qquad Xe_{\ell-1}=0,\\
Te_i=c(\zeta^i-1)e_{i-1}\ (i>0),\qquad Te_0=0.
\end{gather*}
A direct check gives $(TX-\zeta XT)e_i=c(\zeta-1)e_i$ for all $i$, and $X^\ell=T^\ell=0$. The operator $w=c+XT$ is diagonal with the distinct eigenvalues $c\zeta^i$, so its spectral projections lie in the image of $W$. Since the coefficients $c(\zeta^i-1)$, $0<i<\ell$, are nonzero, these projections together with $X$ and $T$ generate all matrix units. Thus $W\to\End(\Omega^\ell)$ is surjective, hence bijective by dimension. Finally suppose $\eta=0$. The element $w$ is nonzero, because its coefficient on the basis element $XT$ is $1$. It is normal, so $wW=Ww$ is an ideal, and $(wW)^\ell=w^\ell W=0$.
\end{proof}

Let $Z_H=Z[(H_1\cdots H_n)^{-1}]$ and $A_H=Z_H\otimes_ZA$. Define integers $b_{ij}=-c_{ij}$ for $i<j$ and $b_{ij}=0$ for $i\geq j$, and put
\begin{align*}
g_i=\prod_{j=1}^nw_j^{b_{ij}},\qquad X_i=g_ix_i,\qquad T_i=g_i^{-1}t_i\qquad\text{in }A_H,
\end{align*}
which makes sense because $w_j^{-1}=H_j^{-1}w_j^{\ell-1}$ in $A_H$. Note that $g_i$ does not involve $w_i$, so it commutes with $x_i$ and $t_i$.

\begin{proposition}\label{YAMWq5xy}
\begin{enumerate}
\item For $i\neq j$, the elements $X_i,T_i$ commute with $X_j,T_j$.
\item $X_iT_i=x_it_i$, so that $h_i+X_iT_i=w_i$, and $T_iX_i-\zeta X_iT_i=(\zeta-1)h_i$.
\item $X_i^\ell=U_i'$ and $T_i^\ell=V_i'$, where $U_i'=U_i\prod_jH_j^{b_{ij}}$ and $V_i'=V_i\prod_jH_j^{-b_{ij}}$.
\item The induced homomorphism of $Z_H$-algebras
\begin{align*}
\bigotimes_{i=1}^nW_{Z_H}(h_i;U_i',V_i')\longrightarrow A_H,\qquad X\otimes1\otimes\cdots\mapsto X_i,\ \ T\mapsto T_i,
\end{align*}
where the tensor product is over $Z_H$, is an isomorphism.
\item $A_H$ is an Azumaya algebra of rank $\ell^{2n}$ over $Z_H$.
\end{enumerate}
\end{proposition}

\begin{proof}
All identities can be checked in $A_{HU}=A\otimes_ZZ[(\prod_iU_iH_i)^{-1}]$, which contains $A_H$ because $A_H$ is free over $Z_H$ and the $U_i$ are regular in $Z_H$. There $x_i$ is invertible.

(2) and (3). Since $g_i$ commutes with $x_i$ and $t_i$, we get $X_iT_i=g_ix_ig_i^{-1}t_i=x_it_i$ and $T_iX_i=t_ix_i$, which gives the rank-one relation. Moreover $X_i^\ell=g_i^\ell x_i^\ell=\prod_jH_j^{b_{ij}}U_i$, and similarly for $T_i$.

(1) By Lemma \ref{YAMGvZb4}(1), $w_jx_k=\zeta^{\delta_{jk}}x_kw_j$, so $g_ix_j=\zeta^{b_{ij}}x_jg_i$ and $x_ig_j=\zeta^{-b_{ji}}g_jx_i$. Hence
\begin{align*}
X_iX_j=g_ix_ig_jx_j=\zeta^{-b_{ji}}g_ig_jx_ix_j=\zeta^{c_{ij}-b_{ji}}g_ig_jx_jx_i
\end{align*}
and $X_jX_i=\zeta^{-b_{ij}}g_jg_ix_jx_i$.
The $g$'s commute, so $X_iX_j=\zeta^{c_{ij}+b_{ij}-b_{ji}}X_jX_i$, and $c_{ij}+b_{ij}-b_{ji}=0$ by the choice of $b$. In $A_{HU}$ we have $T_i=g_i^{-1}x_i^{-1}(w_i-h_i)=X_i^{-1}(w_i-h_i)$, since $x_i$ and $g_i$ commute. For $j\neq i$, $w_i$ commutes with $x_j$ and with every $g_k$, hence with $X_j$. Therefore $T_i$ commutes with $X_j$, and by the same argument with $T_j=X_j^{-1}(w_j-h_j)$.

(4) By (1)--(3) and the universal property of the tensor product of algebras, the homomorphism is well defined. It is surjective: its image contains $w_j=h_j+X_jT_j$, hence $w_j^{-1}=H_j^{-1}w_j^{\ell-1}$ and the $g_i^{\pm1}$, hence $x_i=g_i^{-1}X_i$ and $t_i=g_iT_i$. By Proposition \ref{YAMdf8s7} the source is free of rank $\ell^{2n}$ over $Z_H$, and so is $A_H$ by Proposition \ref{YAMePsVg}. A surjection between free modules of the same finite rank is bijective.

(5) For the $i$-th factor, $\eta=h_i^\ell-(-1)^\ell U_i'V_i'=h_i^\ell-(-1)^\ell U_iV_i=H_i$, a unit of $Z_H$. So each factor is Azumaya by Proposition \ref{YAMdf8s7}, and so is their tensor product.
\end{proof}

\begin{corollary}\label{YAMjSmtN}
For $\fp\in\Spec Z$, $A$ is Azumaya at $\fp$ if and only if $H_1\cdots H_n\notin\fp$.
\end{corollary}

\begin{proof}
If $H_1\cdots H_n\notin\fp$, then $A_\fp$ is a localization of $A_H$, hence Azumaya. Suppose $H_i\in\fp$ and let $\kappa$ be the residue field. In $A\otimes_Z\kappa$ the element $w_i$ is nonzero, since its coefficient on the basis element $x_it_i$ is $1$. It is normal by Lemma \ref{YAMGvZb4}(1), and $w_i^\ell=H_i=0$. Hence it generates a nonzero nilpotent ideal, and $A\otimes_Z\kappa$ is not central simple.
\end{proof}

\begin{remark}
Suppose that $B=\kk$ is algebraically closed and that the $h_i$ are nonzero constants, so that they can be normalized to $1$. Then, after rescaling the generators, $A$ is the alternative quantized Weyl algebra of \cite[Section 1.5]{AJ96} in which all diagonal parameters are equal to $\zeta$ and all cross parameters are powers of $\zeta$, and the normal elements $z_i$ of \cite{AJ96} are the elements $w_i$. Its center and Azumaya locus are determined in \cite[Theorem 7.10]{BM} in arbitrary characteristic. It is also a cocycle twist of a tensor product of rank-one algebras as in \cite[Section 6]{BY}, where the discriminant is computed \cite[Theorem 6.2(a)]{BY}, and the Azumaya locus is identified with its nonvanishing locus when $\operatorname{char}\kk=0$ or $\operatorname{char}\kk>\ell^{2n}$ \cite[Theorem 6.2(b)]{BY}. For $n=1$, the center and the discriminant with respect to the regular trace are in \cite[Section 2]{CYZ}, over an arbitrary commutative domain, and \cite[Theorem 2.6]{CYZ} treats the algebras $W_\Lambda(c;\alpha,\beta)$ over their coefficient ring. Other multiparameter quantized Weyl algebras are treated in \cite{LevittYakimov}. Proposition \ref{YAMWq5xy} realizes the twist explicitly over $Z_H$, for an arbitrary commutative $\kk$-algebra $B$ and arbitrary $h_i$.
\end{remark}

\begin{proposition}\label{YAMNANKG}
Suppose that $B$ is a domain and that the $h_i$ are nonzero, and let $M=\Frac Z$.
\begin{enumerate}
\item $A_M=M\otimes_ZA$ is a central division algebra of degree $\ell^n$ over $M$, and
\begin{align*}
[A_M]=\sum_{i=1}^n\bigl[(a_i,H_i)_\zeta\bigr],\qquad a_i=U_i\prod_{j>i}H_j^{-c_{ij}}.
\end{align*}
\item Each $H_i$ generates a prime ideal of $Z$, and $v_i(f)=\max\{m:H_i^m\mid f\}$ extends to a discrete valuation of $M$ with residue field $\kappa_i=\Frac(Z/H_iZ)$, a purely transcendental extension of $\Frac B$ containing $U_i$.
\item The residue of $[A_M]$ at $v_i$ is the class of
\begin{align*}
r_i=U_i\prod_{j\neq i}H_j^{-c_{ij}}
\end{align*}
in $\kappa_i^\times/\kappa_i^{\times\ell}$, with the convention \eqref{YAMFnR9k}, and it has order $\ell$. In particular $[A_M]$ has period $\ell$ and index $\ell^n$.
\item At every height-one prime $\fp\notin\{H_1Z,\dots,H_nZ\}$ such that $Z_\fp$ is a discrete valuation ring, the residue of $[A_M]$ vanishes.
\end{enumerate}
\end{proposition}

\begin{proof}
(1) $A$ is a domain (Proposition \ref{YAM3cZsA}) and $A_M$ is its localization at the central set $Z\setminus\{0\}$. It is therefore a domain, finite-dimensional over $M$, with center $M$ by Proposition \ref{YAMePsVg}. Hence a central division algebra of dimension $\ell^{2n}$. By Proposition \ref{YAMWq5xy}, $A_M\cong\bigotimes_iM\otimes W_{Z_H}(h_i;U_i',V_i')$. In the $i$-th factor $X_i^\ell=U_i'\in M^\times$ is invertible and $T_i=X_i^{-1}(w_i-h_i)$, so the factor is generated by $X_i$ and $w_i$, with $X_i^\ell=U_i'=a_i$, $w_i^\ell=H_i$ and $w_iX_i=\zeta X_iw_i$ (because $w_i$ commutes with $g_i$). By dimension it is the symbol algebra $(a_i,H_i)_\zeta$.

(2) We have $Z/H_iZ\cong\bigl(B[U_i,V_i]/(U_iV_i-d)\bigr)[U_j,V_j:j\neq i]$ with $d=(-1)^\ell h_i^\ell\neq0$. In $B[U,V]/(UV-d)$ every class has a unique representative $\sum_{k\geq0}\beta_kU^k+\sum_{k>0}\gamma_kV^k$, and the map $V\mapsto d/U$ into $B[U^{\pm1}]$ is injective, because $d^k\gamma_k=0$ forces $\gamma_k=0$. Hence $Z/H_iZ$ is a domain with fraction field $\Frac(B)(U_i)(U_j,V_j:j\neq i)$. As a polynomial in $V_i$, $H_i$ has degree one and leading coefficient $-(-1)^\ell U_i$, so $\deg_{V_i}(H_i^mf)=m+\deg_{V_i}f$ for $f\neq0$ and $\bigcap_mH_i^mZ=0$. Since $H_iZ$ is prime, $v_i$ is additive on products and defines a discrete valuation with valuation ring $Z_{(H_i)}$.

(3) The elements $U_i$ and $H_j$, $j\neq i$, are nonzero in $Z/H_iZ$, so they are units for $v_i$. In the $i$-th symbol, $v_i(a_i)=0$ and $v_i(H_i)=1$, so \eqref{YAMFnR9k} gives the residue $\bar a_i$. For $k\neq i$, $v_i(H_k)=0$ and $v_i(a_k)=-c_{ki}$ if $k<i$, and $0$ otherwise, so the residue of the $k$-th symbol is $H_k^{c_{ki}}=H_k^{-c_{ik}}$ if $k<i$ and trivial otherwise. The residue map is a homomorphism, so the total residue is $\bar a_i\prod_{k<i}H_k^{-c_{ik}}=\bar r_i$. In $\kappa_i=F'(U_i)$, with $F'=\Frac(B)(U_j,V_j:j\neq i)$, the element $\bar r_i$ is $U_i$ times an element of $F'^\times$. Its $U_i$-adic valuation is $1$, so $\bar r_i^k$ is an $\ell$-th power only if $\ell\mid k$. Thus the residue has order $\ell$, the period of $[A_M]$ is at least $\ell$, and it divides $\ell$ because each symbol class does. The index is the degree $\ell^n$ by (1).

(4) $A_\fp$ is Azumaya over the discrete valuation ring $Z_\fp$ by Corollary \ref{YAMjSmtN}, so $[A_M]$ lies in the image of $\Br(Z_\fp)$ and has zero residue.
\end{proof}

For $n=1$ and $B=\kk$, Proposition \ref{YAMNANKG}(1) agrees with Bavula's description of the generic cyclic algebra \cite[Corollary 5.16(1)]{Bavula23}. After normalizing $h_1=1$, his generators are $(\zeta-1)^{-1}t_1$ and $x_1$ and his normal element is $(\zeta-1)^{-1}w_1$, so his description yields $(H_1,V_1)_\zeta$. Since $U_1V_1=(-1)^\ell(1-H_1)$, bimultiplicativity, antisymmetry and the relation $[(H_1,1-H_1)_\zeta]=0$ give $[(H_1,V_1)_\zeta]=[(U_1,H_1)_\zeta]$.

That the non-Azumaya locus is also the ramification divisor of the generic Brauer class is special to the family. The order in $M_2(\kk[x])$ whose lower left entry lies in $x\kk[x]$ is free of rank four over its center $\kk[x]$, and it is not Azumaya at $x=0$, since its fiber there has a nonzero nilpotent ideal, although its generic Brauer class is trivial.

\begin{proposition}\label{YAMscLGn}
Let $\tau=\ell^{-n}\Tr_{A/Z}$, which is the reduced trace on the Azumaya locus, and let $d\in Z$ be the discriminant of $A$ over $Z$ with respect to $\tau$ and the basis of Proposition \ref{YAMePsVg}. Then
\begin{align*}
d=\lambda\prod_{i=1}^nH_i^{N},\qquad N=\ell^{2n-1}(\ell-1),
\end{align*}
where $\lambda=\varepsilon\,\ell^{n\ell^{2n}}$ for some $\varepsilon\in\{\pm1\}\cdot\zeta^{\ZZ}$. In particular $d$ is a unit of $Z_H$, and if $B$ is a domain and the $h_i$ are nonzero, then $v_i(d)=N$ for every $i$.
\end{proposition}

\begin{proof}
Let $Z_U=Z[(U_1\cdots U_n)^{-1}]$ and $A_U=Z_U\otimes_ZA$. Since the $U_j$ are regular, $Z\subseteq Z_U$, and it suffices to prove the identity in $Z_U$. In $A_U$, as in the proof of Proposition \ref{YAMePsVg}, we have $x_j^at_j^b=x_j^{a-b}P_b(w_j)$, where $P_b$ has degree $b$ and leading coefficient a power of $\zeta$, and $x_j^{a-b}=U_j^{-1}x_j^{a-b+\ell}$ if $a<b$. Hence the monomials $m_{(a,b)}=x_1^{a_1}w_1^{b_1}\cdots x_n^{a_n}w_n^{b_n}$, $0\leq a_j,b_j<\ell$, form a $Z_U$-basis of $A_U$. Ordered by their degrees in the $w_j$, the transition matrix from the basis of Proposition \ref{YAMePsVg} is triangular up to a permutation, and its determinant is $\varepsilon_1\prod_jU_j^{-f}$ with $\varepsilon_1\in\{\pm1\}\cdot\zeta^\ZZ$. Here $f=\ell^{2n-2}\cdot\ell(\ell-1)/2=N/2$ is the number of basis elements with $a_j<b_j$.

For $\alpha=(a,b)$ and $\beta=(a',b')$, the relations give
\begin{align*}
m_\alpha m_\beta=\zeta^{k}\prod_j U_j^{\lfloor(a_j+a_j')/\ell\rfloor}H_j^{\lfloor(b_j+b'_j)/\ell\rfloor}\,m_{\overline{\alpha+\beta}},
\end{align*}
where $k\in\ZZ$, and $\overline{\alpha+\beta}$ is $\alpha+\beta$ reduced modulo $\ell$. Left multiplication by $m_\gamma$ maps each basis element to a multiple of a basis element, and to a multiple of a \emph{different} one unless $\gamma\equiv0$. Hence $\Tr(m_\gamma)=0$ for $\gamma\neq0$ and $\Tr(1)=\ell^{2n}$. Therefore $\tau(m_\alpha m_\beta)=0$ unless $\beta\equiv-\alpha$. For $\beta\equiv-\alpha$ it equals $\ell^n\zeta^k\prod_jU_j^{[a_j\neq0]}H_j^{[b_j\neq0]}$, where $[P]$ is $1$ if $P$ holds and $0$ otherwise. The trace matrix is thus monomial. For each $j$, exactly $N$ indices $\alpha$ have $a_j\neq0$, and exactly $N$ have $b_j\neq0$, so its determinant is $\pm\ell^{n\ell^{2n}}\zeta^{k'}\prod_j(U_jH_j)^N$. A change of basis multiplies the discriminant by the square of its determinant. Hence
\begin{align*}
d=\varepsilon\,\ell^{n\ell^{2n}}\prod_jU_j^{N-2f}H_j^{N}=\varepsilon\,\ell^{n\ell^{2n}}\prod_jH_j^{N}.
\end{align*}
Since the $H_j$ are units of $Z_H$, so is $d$. If $B$ is a domain and the $h_i$ are nonzero, then $v_i(H_j)=\delta_{ij}$ by the proof of Proposition \ref{YAMNANKG}(2) and (3), and $v_i(d)=N$.
\end{proof}

The identity can also be obtained from the case $B=\kk[h_1,\dots,h_n]$ by base change, since the basis of Proposition \ref{YAMePsVg}, the multiplication table, the trace and the determinant commute with base change. The discriminant with respect to the regular trace $\Tr_{A/Z}$ is $\ell^{n\ell^{2n}}d$. For $n=1$ it is computed in \cite[Theorem 2.4]{CYZ} over an arbitrary commutative domain.

\begin{proof}[\normalfont\bfseries Proof of Theorem \ref{YAM7Mpzm}]
Part (1) follows from Proposition \ref{YAMePsVg} and Lemma \ref{YAMGvZb4}. Part (2) is Proposition \ref{YAMWq5xy}, and part (3) is Corollary \ref{YAMjSmtN}. Part (4) is Proposition \ref{YAMNANKG}, and part (5) is Proposition \ref{YAMscLGn}.
\end{proof}

We now turn to the Poisson bracket induced on the center by the family $\cA$, and recall its construction \cite{Hayashi}, \cite[Section 2.2]{BG}. Let $\Lambda$ be a commutative ring, $q$ an indeterminate, and $\cA$ a $\Lambda[q^{\pm1}]$-algebra which is torsion-free over $\Lambda[q^{\pm1}]$. Let $\zeta\in\Lambda^\times$ and $A=\cA/(q-\zeta)\cA$. For $a,b\in Z(A)$ choose lifts $\tilde a,\tilde b\in\cA$. Then $[\tilde a,\tilde b]\in(q-\zeta)\cA$, and
\begin{align*}
\{a,b\}=\frac{[\tilde a,\tilde b]}{q-\zeta}\ \bmod (q-\zeta)\cA
\end{align*}
is independent of the lifts. It defines a Poisson bracket on $Z(A)$ \cite{Hayashi}, \cite[Section 2.2]{BG}. Indeed, if $\tilde a$ is replaced by $\tilde a+(q-\zeta)c$, the bracket changes by the class of $[c,\tilde b]$, which vanishes since $b$ is central. Moreover, for $c\in\cA$ the element $[[\tilde a,\tilde b],c]=[\tilde a,[\tilde b,c]]-[\tilde b,[\tilde a,c]]$ lies in $(q-\zeta)^2\cA$: each inner commutator is divisible by $q-\zeta$, and so is the outer commutator with the lift of a central element. Hence $\{a,b\}$ is central. The Leibniz rule and the Jacobi identity follow from the corresponding identities for commutators. For a Poisson order over an affine complex Poisson algebra, Brown and Gordon showed that the fibers over maximal ideals in the same symplectic core are isomorphic \cite{BG}. The comparisons below concern pointwise Poisson ranks and fibers over different points, and are consistent with their theorem. For the multiparameter quantized Weyl algebras of \cite{LevittYakimov}, the induced Poisson bracket on the center and its Poisson prime elements are determined in \cite[Sections 3--4]{LevittYakimov}.

The algebra $\cA$ is free over $B[q^{\pm1}]$, so this construction endows $Z$ with a Poisson bracket for which $B$ is Poisson central. In particular the bracket is $B$-bilinear, and its rank at $\fp\in\Spec Z$, as a bivector on $\Spec Z$ over $\kk$, equals its rank relative to $B$, namely the rank over $\kappa(\fp)$ of the matrix of brackets of $U_1,V_1,\dots,U_n,V_n$. Put $\theta=\ell^2\zeta^{-1}$.

\begin{proposition}\label{YAMWcPte}
The Poisson bracket on $Z$ is determined by
\begin{gather*}
\{V_i,U_i\}=\theta(-1)^{\ell-1}H_i,\qquad \{U_i,U_j\}=\theta c_{ij}U_iU_j,\\
\{V_i,V_j\}=\theta c_{ij}V_iV_j,\qquad\{U_i,V_j\}=-\theta c_{ij}U_iV_j\qquad(i\neq j).
\end{gather*}
Equivalently, with $E_i=U_i\frac{\partial}{\partial U_i}-V_i\frac{\partial}{\partial V_i}$, the Poisson bivector is
\begin{align*}
\pi=\theta\Bigl(\sum_i(-1)^{\ell-1}H_i\,\frac{\partial}{\partial V_i}\wedge\frac{\partial}{\partial U_i}+\sum_{i<j}c_{ij}E_i\wedge E_j\Bigr),
\end{align*}
and the Pfaffian of the matrix $\Pi$ of brackets of $V_1,U_1,\dots,V_n,U_n$, taken in this order, is
\begin{align*}
\operatorname{Pf}(\Pi)=\theta^n(-1)^{n(\ell-1)}H_1\cdots H_n,\qquad\text{so that}\qquad\det\Pi=\theta^{2n}H_1^2\cdots H_n^2.
\end{align*}
\end{proposition}

\begin{proof}
For $N\in\ZZ$, $q^N-1=(q-\zeta)G_N(q)$ with $G_N(\zeta)=N\zeta^{N-1}$ whenever $\zeta^N=1$. For $i\neq j$, the relations give $x_i^\ell x_j^\ell=q^{\ell^2c_{ij}}x_j^\ell x_i^\ell$, so $[x_i^\ell,x_j^\ell]=(q^{\ell^2c_{ij}}-1)x_j^\ell x_i^\ell$ and $\{U_i,U_j\}=\ell^2c_{ij}\zeta^{-1}U_iU_j$. The other cross brackets are computed in the same way.

For the bracket within a pair, let $P(q,W)=\prod_{k=0}^{\ell-1}(q^{-k}W-h_i)=\sum_mp_m(q)W^m\in B[q^{\pm1},W]$. By Lemma \ref{YAMGvZb4}(3), $x_i^\ell t_i^\ell=P(q,w_i)$ and $t_i^\ell x_i^\ell=P(q,q^\ell w_i)$. Hence
\begin{align*}
[t_i^\ell,x_i^\ell]=\sum_mp_m(q)(q^{\ell m}-1)w_i^m=(q-\zeta)\sum_mp_m(q)G_{\ell m}(q)w_i^m.
\end{align*}
Reducing modulo $q-\zeta$, and using $G_{\ell m}(\zeta)=\ell m\zeta^{-1}$, we obtain
\begin{align*}
\{V_i,U_i\}=\ell\zeta^{-1}\Bigl(W\frac{\partial P}{\partial W}\Bigr)(\zeta,w_i).
\end{align*}
Since $P(\zeta,W)=(-1)^\ell(h_i^\ell-W^\ell)$, we get $W\frac{\partial P}{\partial W}(\zeta,W)=(-1)^{\ell+1}\ell W^\ell$, and $w_i^\ell=H_i$ by Lemma \ref{YAMGvZb4}. The formula for $\pi$ follows by evaluating on coordinate functions.

It remains to compute the Pfaffian. The entries of $\Pi$ are the coefficients of $\pi$, which are polynomials with integer coefficients in $\theta$, the $c_{ij}$, the $U_i,V_i$ and the $H_i$. Let $S$ be the polynomial ring over $\ZZ$ in independent variables with these names, and let $\Pi_S$ and $\pi_S$ be the corresponding generic matrix and bivector over $S$. It suffices to prove the identity for $\Pi_S$, since $\Pi$ is obtained by specialization and the Pfaffian is a polynomial with integer coefficients in the entries. Over any commutative ring, $\pi_S^{\wedge n}=n!\operatorname{Pf}(\Pi_S)\,\frac{\partial}{\partial V_1}\wedge\frac{\partial}{\partial U_1}\wedge\cdots\wedge\frac{\partial}{\partial V_n}\wedge\frac{\partial}{\partial U_n}$. We compute $\pi_S^{\wedge n}$. The bivector $\frac{\partial}{\partial V_i}\wedge\frac{\partial}{\partial U_i}$ spans the top exterior power of the $i$-th coordinate plane, and $E_i$ lies in that plane. A product of $n$ terms of $\pi_S$ is nonzero only if it contains two independent directions from each plane. A factor $E_i\wedge E_j$ contributes only the direction $E_i$ to plane $i$, and the second direction can come neither from $\frac{\partial}{\partial V_i}\wedge\frac{\partial}{\partial U_i}$, which already fills the plane, nor from another factor $E_i\wedge E_k$. Hence only the products of the diagonal terms survive, and
\begin{align*}
\pi_S^{\wedge n}=n!\,\theta^n(-1)^{n(\ell-1)}H_1\cdots H_n\,\frac{\partial}{\partial V_1}\wedge\frac{\partial}{\partial U_1}\wedge\cdots\wedge\frac{\partial}{\partial V_n}\wedge\frac{\partial}{\partial U_n}.
\end{align*}
Since $S$ is torsion-free, we may cancel $n!$, which gives the formula for $\operatorname{Pf}(\Pi_S)$. The determinant is the square of the Pfaffian.
\end{proof}

The detour through the generic ring is necessary. Over a field of characteristic $p\leq n$ the top power $\pi^{\wedge n}$ vanishes identically, and it carries no information on the rank, whereas the Pfaffian identity holds over every base.

At $q=1$ the same construction gives the bracket on $B[x_i,t_i]$ with $\{t_i,x_i\}=w_i$, $\{w_i,x_j\}=\delta_{ij}w_ix_j$, $\{w_i,w_j\}=0$ and $\{x_i,x_j\}=c_{ij}x_ix_j$. Its degeneracy divisor is $w_1\cdots w_n=0$, the zero set of the section ideals. At $q=\zeta$ the degeneracy divisor is $H_1\cdots H_n=0$, cut out by the central powers $w_i^\ell$. The relation between the two is through the noncommutative family, not through the map $(x_i,t_i)\mapsto(x_i^\ell,t_i^\ell)$: over $\kk$, $h_i^\ell-(-1)^\ell(x_it_i)^\ell=\prod_{k=0}^{\ell-1}(h_i+\zeta^kx_it_i)$ has $\ell$ factors, only one of which is $w_i$.

\begin{proposition}\label{YAMcd5f4}
Let $\fp\in\Spec Z$, let $\Pi(\fp)\in M_{2n}(\kappa(\fp))$ be the matrix of the brackets of $U_1,V_1,\dots,U_n,V_n$ modulo $\fp$, and put
\begin{align*}
J=\{i:H_i\notin\fp\},\qquad I=\{i:H_i\in\fp,\ U_i\notin\fp\text{ or }V_i\notin\fp\},\qquad L=\{i:h_i,U_i,V_i\in\fp\}.
\end{align*}
These three sets partition $\{1,\dots,n\}$, and $\rk\Pi(\fp)=2|J|+\rk_{\kappa(\fp)}C_{II}$. If $h_i\notin\fp$ whenever $H_i\in\fp$, then $L=\varnothing$.
\end{proposition}

\begin{proof}
If $H_i\in\fp$ and $U_i,V_i\in\fp$, then $h_i^\ell=H_i+(-1)^\ell U_iV_i\in\fp$, so $h_i\in\fp$. Conversely, if $h_i,U_i,V_i\in\fp$, then $H_i\in\fp$. This gives the partition and the last assertion. Put $I_0=I\cup L$, and order the coordinates as $U_1,V_1,\dots,U_n,V_n$. By Proposition \ref{YAMWcPte}, $\Pi=\theta(P+ECE^{\mathsf T})$, where $P$ is block diagonal with $2\times2$ blocks $(-1)^{\ell-1}H_i\begin{psmallmatrix}0&-1\\1&0\end{psmallmatrix}$, and $E$ is the $2n\times n$ matrix whose $i$-th column is the coordinate vector of $E_i$, with entries $U_i$ and $-V_i$ in the $i$-th block and $0$ elsewhere. Reduce modulo $\fp$ and reorder the blocks so that those indexed by $J$ come first. Then $P=\operatorname{diag}(P_J,0)$ with $P_J$ invertible, and $E=\operatorname{diag}(E_J,E_{I_0})$, so that
\begin{align*}
\Pi/\theta=\begin{pmatrix}\Pi_J&E_JC_{JI_0}E_{I_0}^{\mathsf T}\\ E_{I_0}C_{I_0J}E_J^{\mathsf T}&E_{I_0}C_{I_0I_0}E_{I_0}^{\mathsf T}\end{pmatrix},\qquad \Pi_J=P_J+E_JC_{JJ}E_J^{\mathsf T}.
\end{align*}
Since each column of $E_J$ lies in its own block and $P_J^{-1}$ is block diagonal and alternating, $E_J^{\mathsf T}P_J^{-1}E_J=0$. Consequently $\Pi_J$ is invertible with $\Pi_J^{-1}=P_J^{-1}-P_J^{-1}E_JC_{JJ}E_J^{\mathsf T}P_J^{-1}$, as one checks by multiplying out, and $E_J^{\mathsf T}\Pi_J^{-1}E_J=0$. The Schur complement of $\Pi_J$ is therefore
\begin{align*}
E_{I_0}C_{I_0I_0}E_{I_0}^{\mathsf T}-E_{I_0}C_{I_0J}\bigl(E_J^{\mathsf T}\Pi_J^{-1}E_J\bigr)C_{JI_0}E_{I_0}^{\mathsf T}=E_{I_0}C_{I_0I_0}E_{I_0}^{\mathsf T},
\end{align*}
and $\rk\Pi(\fp)=\rk\Pi_J+\rk(E_{I_0}C_{I_0I_0}E_{I_0}^{\mathsf T})=2|J|+\rk_{\kappa(\fp)}C_{II}$, all ranks being taken over $\kappa(\fp)$. Indeed, the columns of $E$ indexed by $I$ are nonzero and lie in distinct blocks, whereas those indexed by $L$ vanish.
\end{proof}

In particular the maximal Poisson rank $2n$ is attained exactly off $V(H_1\cdots H_n)$, the Azumaya locus of Corollary \ref{YAMjSmtN}. For general results relating Poisson structures, discriminant ideals and Azumaya loci, see \cite{BY24,MNTY24}. At a point lying on exactly one divisor the corank is two, whereas at an intersection of several divisors the corank can be smaller than twice their number. Note that $C_{II}$ is reduced into the residue field $\kappa(\fp)$. When $\kappa(\fp)$ has characteristic $p>0$, its rank is the number of nonzero Smith invariant factors of $C_{II}$ prime to $p$, that is, twice the number of its alternating elementary divisors prime to $p$ (see \eqref{YAM9jyLt} below), and it may be smaller than the rank over $\QQ$.

Near the divisors we use logarithmic forms. We assume that $B$ is a smooth integral $\kk$-algebra and that the $h_i$ are nonzero, and work over $B_h=B[(h_1\cdots h_n)^{-1}]$ and $Z_h=Z\otimes_BB_h$. All forms and vector fields are relative to $B_h$. Put $D_i=V(H_i)$ and $D=\bigcup_iD_i$ in $\Spec Z_h$. Each $D_i$ is smooth over $B_h$, because $U_iV_i=(-1)^\ell h_i^\ell$ is a unit on it, and the $D_i$ involve disjoint sets of coordinates. Hence $D$ is a relative simple normal crossing divisor. On the open set where all $U_i$ are invertible, $U_i$ and $H_i$ are coordinates, with $V_i=(-1)^\ell U_i^{-1}(h_i^\ell-H_i)$, and Proposition \ref{YAMWcPte} gives
\begin{align}\label{YAMeLg2d}
\{U_i,U_j\}=\theta c_{ij}U_iU_j,\qquad\{H_i,U_j\}=\theta\delta_{ij}H_iU_j,\qquad\{H_i,H_j\}=0.
\end{align}
Indeed $U_iV_i$ is annihilated by $E_i$, so the cross terms of $\pi$ do not contribute to brackets with $H_i$, and $\{H_i,U_i\}=-(-1)^\ell U_i\{V_i,U_i\}=\theta H_iU_i$.

\begin{proposition}\label{YAMpLg4d}
The Poisson bivector on $\Spec Z_h$ is a nondegenerate logarithmic bivector along $D$. On the open set where all $U_i$ are invertible, its inverse, in the sense that $\omega(\pi^\sharp\alpha,\cdot)=\alpha$ with $\pi^\sharp\alpha=\pi(\alpha,\cdot)$, is
\begin{align*}
\omega=\theta^{-1}\Bigl(\sum_id\log U_i\wedge d\log H_i+\sum_{i<j}c_{ij}\,d\log H_i\wedge d\log H_j\Bigr).
\end{align*}
Its residue along $D_i$, with $d\log H_i$ placed first, is $-\theta^{-1}d\log r_i|_{D_i}$, where $r_i=U_i\prod_{j\neq i}H_j^{-c_{ij}}$ represents the residue of the generic Brauer class at $D_i$ (Proposition \ref{YAMNANKG}(3)).
\end{proposition}

\begin{proof}
By \eqref{YAMeLg2d} and the corresponding identity for $V_i$, every ideal $(H_i)$ is a Poisson ideal. Hence $\pi$ is a section of the second exterior power of the logarithmic tangent bundle. By Proposition \ref{YAMWcPte}, the Pfaffian of $\pi$ in the coordinate frame is a unit times $H_1\cdots H_n$. Near a point of $\Spec Z_h$, the inclusion of the logarithmic tangent bundle into the tangent bundle has determinant equal, up to a unit, to the product of the $H_i$ vanishing at that point, and the Pfaffian of $\pi$ in a logarithmic frame is obtained by dividing by this determinant. It is therefore a unit, so $\pi$ is nondegenerate as a logarithmic bivector. This argument is valid in every characteristic, because it uses the Pfaffian and not the top exterior power of $\pi$. On the chart, in the logarithmic frame $(d\log U_1,\ldots,d\log U_n,d\log H_1,\ldots,d\log H_n)$, \eqref{YAMeLg2d} gives the matrix $\theta\begin{psmallmatrix}C&-I\\ I&0\end{psmallmatrix}$, whose inverse is $\theta^{-1}\begin{psmallmatrix}0&I\\-I&C\end{psmallmatrix}$. This gives $\omega$. It is closed on this chart, being a combination with constant coefficients of products of logarithmic differentials, and hence everywhere, since the sheaf of relative logarithmic $3$-forms is locally free and $\Spec Z_h$ is integral. The terms of $\omega$ containing $d\log H_i$ are $-\theta^{-1}d\log H_i\wedge d\log U_i$ and $\theta^{-1}c_{ij}\,d\log H_i\wedge d\log H_j$ for $j\neq i$, so the residue is $\theta^{-1}(-d\log U_i+\sum_{j\neq i}c_{ij}d\log H_j)=-\theta^{-1}d\log r_i$.
\end{proof}

The residue of $\omega$ along $D_i$ is a logarithmic form on $D_i$ with further poles along $D_i\cap D_j$, where the iterated residue is $\theta^{-1}c_{ij}$. Correspondingly, the Brauer residue $r_i$ has valuation $-c_{ij}$ along $D_i\cap D_j$. The logarithmic form stays nondegenerate along the intersections, while the ordinary Poisson rank drops by more than two there whenever the cross terms vanish, in accordance with Proposition \ref{YAMcd5f4}.

Proposition \ref{YAMpLg4d} attaches to each component $D_i$ an actual rational function $r_i$, whereas the Brauer class only sees the class of $r_i$ modulo $\ell$-th powers. The next result makes the comparison precise. Let $F=\Frac B$ and let $\kappa_i$ be the function field of $D_i$, as in Proposition \ref{YAMNANKG}(2).

The comparison has a Milnor $K$-theoretic form. Put
\begin{align*}
\nu_C=\sum_i\{U_i,H_i\}+\sum_{i<j}c_{ij}\{H_i,H_j\}\in K_2^M(M).
\end{align*}
By bilinearity and antisymmetry of symbols, Proposition \ref{YAMNANKG}(1) shows that $[A_M]$ is the image of $\nu_C$ under the Galois symbol $K_2^M(M)/\ell\to\Br(M)[\ell]$, whereas Proposition \ref{YAMpLg4d} gives $\omega=\theta^{-1}d\log\nu_C$ in $\Omega^2_{M/F}$. With the convention \eqref{YAMFnR9k}, the tame symbol of $\nu_C$ at $v_i$ is $\bar r_i$. The comparison of residues in the next theorem thus follows from the compatibility of logarithmic differentials with tame symbols. What the deformation and the tensor product decomposition provide is an explicit common lift of the two invariants to Milnor $K$-theory, which depends on the integral matrix $C$ and not only on $A$.

\begin{proposition}\label{YAMYveaZ}
Assume that $B$ is a smooth integral $\kk$-algebra and that the $h_i$ are nonzero, and keep the notation of Proposition \ref{YAMpLg4d}.
\begin{enumerate}
\item On $\Spec Z_h$, the degeneracy divisor of $\pi$, the ramification divisor of $[A_M]$ and the non-Azumaya locus of $A$ all equal $D=V(H_1\cdots H_n)$.
\item The residue of $\omega$ along $D_i$ is $-\theta^{-1}d\log\bar r_i$, and the class of $\bar r_i$ in $\kappa_i^\times/\kappa_i^{\times\ell}$ is the residue of $[A_M]$ along $D_i$, with the convention of \eqref{YAMFnR9k}.
\item Suppose that $\kk$ has characteristic zero. Then the residue of $\omega$ along $D_i$ determines $\bar r_i$ up to a factor in $F^\times$. Conversely, the elements $\bar r_if^\ell$ with $f\in\kappa_i^\times$ all have the same class in $\kappa_i^\times/\kappa_i^{\times\ell}$, and $d\log(\bar r_if^\ell)=d\log\bar r_i$ if and only if $f\in F^\times$.
\item Let $C'$ be an integral skew-symmetric matrix and replace $C$ by $C+\ell C'$. Then $A$ and $[A_M]$ are unchanged, while $r_i$ is replaced by $r_i\prod_{j\neq i}H_j^{-\ell c'_{ij}}$ and the residue of $\omega$ along $D_i$ changes by $\ell\theta^{-1}\sum_{j\neq i}c'_{ij}\,d\log H_j$. This change is nonzero if and only if $c'_{ij}\neq0$ in $\kk$ for some $j\neq i$.
\end{enumerate}
\end{proposition}

\begin{proof}
(1) By Proposition \ref{YAMWcPte}, the Pfaffian of $\pi$ is a unit times $H_1\cdots H_n$, so $\pi$ has maximal rank exactly off $D$. By Corollary \ref{YAMjSmtN}, the non-Azumaya locus is $D$. By Proposition \ref{YAMNANKG}(3) and (4), the residue of $[A_M]$ is nonzero along each $D_i$ and vanishes at every other height-one prime of the regular ring $Z_h$.

(2) This combines Proposition \ref{YAMpLg4d} with Proposition \ref{YAMNANKG}(3).

(3) The derivative $d$ is relative to $B_h$, so on $\kappa_i$ it is the universal derivation of $\kappa_i$ over $F$. By the proof of Proposition \ref{YAMNANKG}(2), $\kappa_i$ is a purely transcendental extension of $F$. In characteristic zero the kernel of $d\colon\kappa_i\to\Omega_{\kappa_i/F}$ is therefore $F$. If $d\log g=d\log g'$, then $d(g'/g)=0$, so $g'/g\in F^\times$. This proves the first assertion. For the second, $d\log(\bar r_if^\ell)=d\log\bar r_i+\ell\,d\log f$, and $\ell\,d\log f=0$ if and only if $df=0$, that is, $f\in F^\times$.

(4) The relations of $A$ involve $C$ only through the roots of unity $\zeta^{c_{ij}}$, which do not change. The formula for $r_i$ in Proposition \ref{YAMNANKG}(3) gives the new representative, and the change of residue follows from (2). For $j\neq i$, the restriction of $H_j$ to $D_i$ is $h_j^\ell-(-1)^\ell U_jV_j$, and $U_j,V_j$, $j\neq i$, are part of a transcendence basis of $\kappa_i$ over $F$. Hence the forms $dH_j$, $j\neq i$, are linearly independent in $\Omega_{\kappa_i/F}$, and $\ell\theta^{-1}$ is a unit of $\kk$.
\end{proof}

\begin{proof}[\normalfont\bfseries Proof of Theorem \ref{YAMMTxbz}]
When the $h_i$ are units of $B$, we have $B_h=B$ and $\Spec Z_h=\Spec Z$. Part (1) is Proposition \ref{YAMpLg4d} together with Proposition \ref{YAMYveaZ}(1), and parts (2) to (4) are Proposition \ref{YAMYveaZ}(2) to (4).
\end{proof}

The algebra $A$ and its Brauer class depend on $C$ modulo $\ell$, the elements $r_i$ on $C$ itself, and $\pi$ and $\omega$ on the image of $C$ in $M_n(\kk)$. In characteristic zero, $\pi$ therefore determines $C$. In characteristic $p>0$, $\pi$ sees $C$ modulo $p$ and the Brauer class sees $C$ modulo $\ell$, and for $n\geq2$, since $p\nmid\ell$, neither determines the other. In all cases the logarithmic residues are the differentials of the representatives $r_i$ of the Brauer residues singled out by the family $\cA$ over $B[q^{\pm1}]$, and these representatives are not invariants of $A$. Off $\Spec Z_h$, where some $h_i$ vanish, the divisors $D_i$ may be singular, but Corollary \ref{YAMjSmtN} still identifies the non-Azumaya locus with $V(H_1\cdots H_n)$. The polar divisor $x_i=0$ of $u=-h_i/x_i$ (Example \ref{YAM4UqTS}) and the degeneracy divisor $w_1\cdots w_n=0$ at $q=1$ live on $\Spec B[x_i]$ and $\Spec B[x,t]$, and are related to $D$ only through the family $\cA$.

We now determine the simple modules of the geometric fibers of $A$ over $\Spec Z$, including those over points where some $h_i$ vanish. For $\fp\in\Spec Z$ and an algebraically closed field $\Omega$ containing $\kappa(\fp)$, the geometric fiber is $A\otimes_Z\Omega$. When $\kk$ is algebraically closed and $\fm$ is a maximal ideal with $Z/\fm=\kk$, one may take $\Omega=\kk$, and $A\otimes_Z\Omega=A/\fm A$. In general $Z/\fm$ need not equal $\kk$, for instance when $B=\kk(s)$.

Let $C'$ be an alternating matrix in $M_m(\ZZ)$. There are $P\in\GL_m(\ZZ)$ and unique positive integers $d_1\mid d_2\mid\cdots\mid d_r$ such that
\begin{align}\label{YAM9jyLt}
P^{\mathsf T}C'P=\bigoplus_{k=1}^r\begin{pmatrix}0&d_k\\-d_k&0\end{pmatrix}\oplus0_{m-2r}
\end{align}
\cite[Chapter IV, Section 3]{Newman}. We call $d_1,\dots,d_r$ the \emph{alternating elementary divisors} of $C'$. The nonzero Smith invariant factors of $C'$ are $d_1,d_1,\dots,d_r,d_r$.

\begin{proposition}\label{YAMFWXFB}
Let $\fp\in\Spec Z$, let $\Omega$ be an algebraically closed field containing $\kappa(\fp)$, and put $\bar A=A\otimes_Z\Omega$. Let $J$, $I$ and $L$ be as in Proposition \ref{YAMcd5f4}. For $i\in I$ let $\epsilon_i=1$ if $U_i\notin\fp$ and $\epsilon_i=-1$ otherwise, and let $G=(\ZZ/\ell)^I$. Let $\Omega^\alpha[G]$ be the $\Omega$-algebra with basis $Y^a=\prod_{i\in I}Y_i^{a_i}$, $a\in G$, the product taken in increasing order of $i$, and relations $Y_i^\ell=1$ and $Y_iY_{i'}=\zeta^{\epsilon_i\epsilon_{i'}c_{ii'}}Y_{i'}Y_i$. Thus $Y^aY^b=\alpha(a,b)Y^{a+b}$ for a $2$-cocycle $\alpha\colon G\times G\to\mu_\ell$, whose commutator bicharacter is
\begin{align*}
\beta(a,b)=\frac{\alpha(a,b)}{\alpha(b,a)}=\zeta^{\sum_{i,i'}\epsilon_i\epsilon_{i'}a_ic_{ii'}b_{i'}}.
\end{align*}
Let $G_0\subseteq G$ be the radical of $\beta$. Then:
\begin{enumerate}
\item $\bar A$ modulo its Jacobson radical is isomorphic to $M_{\ell^{|J|}}(\Omega)\otimes\Omega^{\alpha}[G]$.
\item $\bar A$ has exactly $|G_0|$ isomorphism classes of simple modules, each of dimension $\ell^{|J|}\sqrt{\ell^{|I|}/|G_0|}$.
\item If $d_1,\dots,d_r$ are the alternating elementary divisors of $C_{II}$, this dimension equals
\begin{align*}
\ell^{|J|}\prod_{k=1}^r\frac{\ell}{\gcd(\ell,d_k)},\qquad\text{and}\qquad|G_0|=\ell^{|I|-2r}\prod_{k=1}^r\gcd(\ell,d_k)^2.
\end{align*}
If $\ell$ is prime, the dimension is $\ell^{|J|+\frac12\rk_{\FF_\ell}(C_{II})}$.
\end{enumerate}
\end{proposition}

\begin{proof}
Identify elements of $Z$ with their images in $\Omega$, so that $z\in Z$ vanishes in $\Omega$ if and only if $z\in\fp$. The algebra $\bar A$ has the presentation of $A$ over $\Omega$, with $h_i$ replaced by its image. For $j\in J$, $w_j$ is invertible since $w_j^\ell=H_j\neq0$. For $i\in I$, let $y_i=x_i$ if $\epsilon_i=1$ and $y_i=t_i$ otherwise. Then $y_i^\ell$ is a nonzero scalar, so $y_i$ is invertible, and $w_i$ is normal with $w_i^\ell=H_i=0$. For $i\in L$, the generators $x_i$ and $t_i$ are normal with $x_i^\ell=U_i=0$ and $t_i^\ell=V_i=0$.

Let $N$ be the ideal generated by the $w_i$, $i\in I$, and the $x_i,t_i$, $i\in L$. It is a finite sum of ideals generated by normal nilpotent elements, hence nilpotent. We compute the dimension of $\bar A/N$. For $i\in I$, the relations $w_i=h_i+x_it_i$ and the invertibility of $y_i$ allow us to replace the other generator of the pair by $w_i$, as in the proof of Proposition \ref{YAMePsVg}. This gives a basis of $\bar A$ in which the $i$-th pair contributes $y_i^aw_i^b$ for $i\in I$ and $x_i^at_i^b$ for $i\notin I$, with exponents less than $\ell$. The ideal $N$ is spanned by the basis elements with some $b_i\geq1$ for $i\in I$, or with $(a_i,b_i)\neq(0,0)$ for $i\in L$. Hence $\dim\bar A/N=\ell^{2|J|+|I|}$. In $\bar A/N$, for $i\in I$, we have $x_it_i=t_ix_i=-h_i$, so the generator other than $y_i$ equals $-h_iy_i^{-1}$.

For $j\in J$ put $X_j=g^J_jx_j$ and $T_j=(g^J_j)^{-1}t_j$ with $g^J_j=\prod_{k\in J,k>j}w_k^{-c_{jk}}$, and for $i\in I$ put $Y'_i=y_i\prod_{j\in J}w_j^{-\epsilon_ic_{ij}}$. The computation in the proof of Proposition \ref{YAMWq5xy} shows that the $X_j,T_j$, $j\in J$, generate pairwise commuting rank-one algebras $W_\Omega(h_j;U'_j,V'_j)$ with $\eta=H_j\neq0$, each isomorphic to $M_\ell(\Omega)$ by Proposition \ref{YAMdf8s7}. The generator $y_i$ has weight $\epsilon_ie_i$, so $y_ix_j=\zeta^{\epsilon_ic_{ij}}x_jy_i$ and $y_it_j=\zeta^{-\epsilon_ic_{ij}}t_jy_i$ for $j\neq i$, while $w_j^{m}x_j=\zeta^{m}x_jw_j^{m}$ and $w_j^mt_j=\zeta^{-m}t_jw_j^m$. Hence $Y'_i$ commutes with $x_j$, $t_j$ and every $w_k$, $k\in J$, and therefore with $X_j$ and $T_j$. Moreover $Y'_iY'_{i'}=\zeta^{\epsilon_i\epsilon_{i'}c_{ii'}}Y'_{i'}Y'_i$ for $i,i'\in I$, and $(Y'_i)^\ell$ is a nonzero scalar. Choosing $\mu_i\in\Omega$ with $\mu_i^\ell=(Y'_i)^\ell$, we obtain a homomorphism
\begin{align*}
\Bigl(\bigotimes_{j\in J}W_\Omega(h_j;U'_j,V'_j)\Bigr)\otimes\Omega^\alpha[G]\longrightarrow\bar A/N,\qquad Y_i\mapsto\mu_i^{-1}Y'_i.
\end{align*}
It is surjective, since $x_j,t_j$ are recovered from $X_j,T_j$ and the $w_k=h_k+X_kT_k$, and $y_i=Y'_i\prod_jw_j^{\epsilon_ic_{ij}}$ determines the $i$-th pair for $i\in I$. Both sides have dimension $\ell^{2|J|+|I|}$, so it is an isomorphism. The twisted group algebra is semisimple by Maschke's theorem for twisted group algebras, as $\ell$ is invertible in $\Omega$. Hence $\bar A/N$ is semisimple, $N$ is the Jacobson radical, and (1) holds.

For (2) it suffices, by Morita equivalence, to show that $\Omega^\alpha[G]$ has $|G_0|$ simple modules, all of dimension $\sqrt{|G|/|G_0|}$. Since $Y^aY^b=\beta(a,b)Y^bY^a$, conjugation by $Y_i$ multiplies $Y^a$ by $\beta(e_i,a)$, so an element $\sum\lambda_aY^a$ is central if and only if $\lambda_a=0$ for $a\notin G_0$. The center is therefore the twisted group algebra $\Omega^{\alpha'}[G_0]$, where $\alpha'$ is the restriction of $\alpha$ to $G_0$. The commutator bicharacter of $\alpha'$ is the restriction of $\beta$, which is trivial. For a finite abelian group of order invertible in the algebraically closed field $\Omega$, a $2$-cocycle with values in $\Omega^\times$ is a coboundary if and only if its commutator bicharacter is trivial. Hence the center is isomorphic to $\Omega[G_0]\cong\Omega^{G_0}$. For each of the $|G_0|$ primitive central idempotents $\varepsilon$, the algebra $\varepsilon\,\Omega^\alpha[G]$ is spanned by the $\varepsilon Y^{a}$, $a$ running over coset representatives of $G_0$. It has dimension $|G/G_0|$, it is semisimple, and its center is $\Omega\varepsilon$, so it is a full matrix algebra of degree $\sqrt{|G|/|G_0|}$.

For (3), the matrix of the exponent of $\beta$ is $\epsilon C_{II}\epsilon$ with $\epsilon=\operatorname{diag}(\epsilon_i)\in\GL_{|I|}(\ZZ)$. Since $\epsilon=\epsilon^{\mathsf T}$, this matrix is congruent to $C_{II}$ and has the same alternating elementary divisors. Choose $P$ as in \eqref{YAM9jyLt} for $\epsilon C_{II}\epsilon$. Reduction of $P$ modulo $\ell$ is an automorphism of $G$ carrying $\beta$ to the corresponding orthogonal sum. A block $d\begin{psmallmatrix}0&1\\-1&0\end{psmallmatrix}$ on $(\ZZ/\ell)^2$ has radical $\{(a,b):da\equiv db\equiv0\}$, of order $\gcd(\ell,d)^2$, and a zero block has radical $\ZZ/\ell$. This gives both formulas. If $\ell$ is prime, $\ell/\gcd(\ell,d_k)$ is $\ell$ or $1$ according as $\ell\nmid d_k$ or $\ell\mid d_k$, and the number of blocks with $\ell\nmid d_k$ is $\frac12\rk_{\FF_\ell}C_{II}$.
\end{proof}

The proof also gives the nilpotence index of the Jacobson radical $N$ of $\bar A$. Put $m=(\ell-1)(|I|+2|L|)$. Then $N^{m+1}=0$, and $N^m\neq0$ if $I\cup L\neq\varnothing$. Indeed, $N$ is generated by the $|I|+2|L|$ normal elements $w_i$, $i\in I$, and $x_i,t_i$, $i\in L$, which commute pairwise up to nonzero scalars, since $h_i=0$ for $i\in L$, and whose $\ell$-th powers vanish. As these generators are normal, $N^s$ is spanned by the products of $s$ generators multiplied by elements of $\bar A$, and a product of more than $m$ generators contains some generator at least $\ell$ times. Conversely, $\prod_{i\in I}w_i^{\ell-1}\prod_{i\in L}x_i^{\ell-1}t_i^{\ell-1}$ lies in $N^m$, and up to a nonzero scalar it is an element of the basis of $\bar A$ used in the proof.

\begin{proof}[\normalfont\bfseries Proof of Theorem \ref{YAMSePzm}]
Part (1) is Proposition \ref{YAMcd5f4}, and part (2) is Proposition \ref{YAMFWXFB}(2) and (3).
\end{proof}

By Proposition \ref{YAMcd5f4}, the Poisson rank at $\fp$ is $2|J|+\rk_{\kappa(\fp)}C_{II}$, where $C_{II}$ is reduced into $\kappa(\fp)$, while $\log_\ell$ of the dimension of the simple $\bar A$-modules is $|J|+\sum_k\log_\ell(\ell/\gcd(\ell,d_k))$. Thus the rank depends on $C_{II}$ modulo the characteristic of $\kk$, and the dimension on $C_{II}$ modulo $\ell$. If $\kk$ has characteristic zero, then $\rk_{\kappa(\fp)}C_{II}=2r$, and the dimension is $\ell^{\frac12\rk\Pi(\fp)}$ if and only if $\gcd(\ell,d_k)=1$ for all $k$. If $\kk$ has characteristic $p>0$, then $p\nmid\ell$, the rank is twice the number of $d_k$ prime to $p$, and $d_k$ contributes the factor $\ell/\gcd(\ell,d_k)$ to the dimension. For composite $\ell$ this factor may be a proper divisor of $\ell$ different from $1$: for $\ell=6$ and $d_k=2$ it is $3$. The indices in $L$ contribute to neither invariant. At such points the $i$-th pair degenerates to a quantum plane at the origin, and all its generators act by zero on every simple module.

For $n=2$ and $h_1=h_2=1$, the dimensions $\ell^2$, $\ell$ and $\ell/\gcd(\ell,c_{12})$ given by Proposition \ref{YAMFWXFB} are consistent with those obtained in \cite{MBrank2} for equal orders.

\begin{example}\label{YAM5YC9X}
Let $n=2$, $B=\kk$ algebraically closed of characteristic zero, $h_1=h_2=1$, and let $\fm$ lie on $V(H_1)\cap V(H_2)$, so $I=\{1,2\}$ and $J=L=\varnothing$. If $c_{12}=\ell$, the Poisson rank at $\fm$ is $2$, but $\beta$ is trivial: there are $\ell^2$ simple modules, all one-dimensional. If $c_{12}=1$, the Poisson rank is again $2$, but $\kk^\alpha[G]\cong M_\ell(\kk)$, and there is a unique simple module, of dimension $\ell$. If $c_{12}=0$, the algebra and the fiber are the same as for $c_{12}=\ell$, but the Poisson rank at $\fm$ is $0$. In all cases the fiber contains the nonzero nilpotent ideal $N$ and is not Azumaya. Finally, let $c_{12}=\ell$ and let $\fm'$ lie on $V(H_1)$ but not on $V(H_2)$. Then $J=\{2\}$ and $I=\{1\}$, the Poisson rank at $\fm'$ is again $2$, and there are $\ell$ simple modules, of dimension $\ell$. Thus, for a single algebra with a single Poisson structure, the fibers at two points of the same Poisson rank have different simple modules. So neither the Azumaya property nor the Poisson rank determines the dimensions of the simple modules.
\end{example}

The discrepancy also occurs in the other direction, and then it comes from the characteristic of $\kk$ rather than from $\ell$.

\begin{example}\label{YAMUJ6yU}
Let $\kk$ be algebraically closed of characteristic $3$, $\ell=2$ and $\zeta=-1$. Take $n=2$, $B=\kk$, $h_1=h_2=1$ and $c_{12}=3$, and let $\fm$ be the point $U_i=V_i=1$, which lies on $V(H_1)\cap V(H_2)$ since $H_i=1-U_iV_i$. Then $I=\{1,2\}$ and $J=L=\varnothing$. The matrix $C_{II}$ has the single alternating elementary divisor $3$ and vanishes in $\kk$, so the Poisson bivector vanishes at $\fm$. Since $\gcd(2,3)=1$, Proposition \ref{YAMFWXFB} gives a unique simple module, of dimension $2$. Over $\QQ$ the matrix $C_{II}$ has rank $2$, which is the Poisson rank one would read off in characteristic zero. Hence the relation between the rank of the Poisson structure and the dimensions of simple modules must be computed over the residue field, and even then it is not an equality.
\end{example}

\section{Differential polynomial rings}\label{YAMc39we}

In this section, $\sigma=\id$ and we prove Theorem \ref{YAMWAPaF}. A nonzero derivation of a commutative ring is not inner, even after localization at regular elements, so there is no section ideal, and its role is played by the $\delta$-stable ideals. Throughout, $R$ is a commutative ring, $\delta$ a derivation of $R$, $R^\delta=\ker\delta$, and $A=R[t;\delta]$. We use the formula
\begin{align}\label{YAMx234f}
t^nr=\sum_{k=0}^n\binom nk\delta^k(r)\,t^{n-k}\qquad(r\in R,\ n\geq0),
\end{align}
which follows from \eqref{YAMHcNXn} by induction.

If $R$ is an algebra over a field $\kk$ and $\delta$ is $\kk$-linear, then $R[t;\delta]$ is the enveloping algebra of the Lie--Rinehart algebra $Re$ with anchor $fe\mapsto f\delta$ \cite{Rinehart}. Graded simplicity of differential polynomial rings over rings graded by an arbitrary group is studied in \cite{AMdiff}. For commutative coefficients the criterion takes the following form, which has a direct proof.

\begin{proposition}
Let $R$ be a commutative ring which is not an $\FF_p$-algebra for any prime $p$. Suppose that $R$ is graded by an abelian group $\Gamma$, and let $\delta\neq0$ be homogeneous of degree $\gamma$. Grade $A=R[t;\delta]$ by \eqref{YAMfb8sN}. The following are equivalent:
\begin{enumerate}
\item $A$ is graded simple.
\item $R$ has no nonzero proper homogeneous $\delta$-stable ideal.
\end{enumerate}
\end{proposition}

\begin{proof}
(1)$\Rightarrow$(2). If $I$ is a nonzero proper homogeneous $\delta$-stable ideal of $R$, then $I[t]=\bigoplus_nIt^n$ is a nonzero proper homogeneous ideal of $A$, since $tI\subseteq It+\delta(I)$.

(2)$\Rightarrow$(1). For every prime $p$, the ideal $pR$ is homogeneous and $\delta$-stable, and it is nonzero by hypothesis. By (2), $pR=R$, so $p$ is invertible in $R$ and $\QQ\subseteq R$. Let $\mathcal J$ be a nonzero homogeneous ideal of $A$, and let $n$ be the least degree in $t$ of a nonzero element of $\mathcal J$. Let $\mathfrak l=\lc_n(\mathcal J)$. It is an ideal of $R$. It is homogeneous: the homogeneous components of an element of $\mathcal J$ lie in $\mathcal J$, and since $\deg(at^n)=\deg a+n\gamma$, the coefficients of $t^n$ in these components are the homogeneous components of the leading coefficient. It is $\delta$-stable: for $f=\sum_{i\leq n}a_it^i\in\mathcal J$, the element $[t,f]=\sum_i\delta(a_i)t^i$ lies in $\mathcal J$ and has degree at most $n$, so its coefficient $\delta(a_n)$ of $t^n$ lies in $\mathfrak l$. Since $\mathfrak l\neq0$, condition (2) gives $\mathfrak l=R$, so $\mathcal J$ contains a homogeneous element $f$ of degree $n$ with leading coefficient $1$. Suppose $n>0$. Choose a homogeneous $r$ with $\delta(r)\neq0$. By \eqref{YAMx234f}, $[f,r]=\sum_ia_i[t^i,r]$ has degree at most $n-1$, and its coefficient of $t^{n-1}$ is $n\delta(r)\neq0$, because $R$ is a $\QQ$-algebra. This contradicts the minimality of $n$. Hence $n=0$, and $\mathcal J\cap R$ is a nonzero homogeneous ideal of $R$. It is $\delta$-stable, since $[t,a]=\delta(a)$, so it equals $R$, and $\mathcal J=A$.
\end{proof}

Without gradings, the same argument gives the criterion of \cite[Proposition 4.22]{ORS}, stated there for rings without $\ZZ$-torsion, which, as noted there, follows from \cite[Theorem 4.1.4]{Jordan75}. The hypothesis on $R$ cannot be dropped. For $R=\FF_p[x^{\pm1}]$, graded by $\deg x=1$, and $\delta=x\frac{d}{dx}$, the only homogeneous ideals of $R$ are $0$ and $R$, but $t^p-t$ is central and homogeneous, and it generates a nonzero proper ideal of $A$. The hypothesis $\delta\neq0$ is needed: $R[t]$ always has the homogeneous ideal $tR[t]$. Condition (2) forces the ideal generated by $\delta(R)$, which is homogeneous, $\delta$-stable and nonzero, to be $R$. The converse fails: $\delta=\frac{\partial}{\partial x}$ on $\kk[x,y]$, graded by total degree, generates the unit ideal, but $yR$ is $\delta$-stable.

From now on $R$ has characteristic $p>0$. Then $[t^p,r]=\delta^p(r)$ for $r\in R$, since $\operatorname{ad}(t)^p=\operatorname{ad}(t^p)$ in characteristic $p$, and $\delta^p$ is again a derivation. The following is a ring-theoretic form of the fact that the Weyl algebra is Azumaya over its $p$-center \cite{Revoy}. Compare \cite{BMR} for the general crystalline setting, and \cite[Theorem 5.4]{Irving79} for the polynomial ring in one variable.

\begin{proposition}\label{YAM32yN2}
Suppose $\delta^p=0$ and $\delta(a)=1$ for some $a\in R$. Then:
\begin{enumerate}
\item $R=\bigoplus_{i=0}^{p-1}R^\delta a^i$, $a^p\in R^\delta$, and $R\cong R^\delta[X]/(X^p-a^p)$.
\item $Z(A)=R^\delta[t^p]$, a polynomial ring, and $A$ is free over it with basis $a^it^j$, $0\leq i,j<p$.
\item $A$ is Azumaya of rank $p^2$ over $R^\delta[t^p]$, and it is split by the free extension $R^\delta[t^p]\to R^\delta[b]$, $t^p\mapsto b^p$.
\end{enumerate}
\end{proposition}

\begin{proof}
(1) For $r\in R$ put $c_{p-1}=\delta^{p-1}(r)/(p-1)!$. Then $c_{p-1}\in R^\delta$ because $\delta^p=0$, and $\delta^{p-1}(r-c_{p-1}a^{p-1})=0$ because $\delta^{p-1}(a^{p-1})=(p-1)!$. Descending induction on the order of nilpotence gives $R=\sum_{i<p}R^\delta a^i$. If $\sum_ic_ia^i=0$ with some $c_i\neq0$, applying $\delta^k$ for the largest such $i=k$ gives $k!c_k=0$, a contradiction. Moreover $\delta(a^p)=pa^{p-1}=0$.

(2) $t^p$ is central, since $[t^p,r]=\delta^p(r)=0$. Since $[t,a]=1$, we have $[t^i,a]=it^{i-1}$. Commuting $\sum_ir_it^i$ with $a$ gives $\sum_iir_it^{i-1}=0$, so $r_i=0$ unless $p\mid i$. Commuting with $t$ then gives $\delta(r_i)=0$. Freeness follows from (1) and the basis $\{t^i\}$.

(3) Let $V=R\otimes_{R^\delta}R^\delta[b]$, a free $R^\delta[b]$-module of rank $p$, and let $A\otimes_{R^\delta[t^p]}R^\delta[b]\to\End_{R^\delta[b]}(V)$ send $r$ to multiplication by $r$ and $t$ to $\delta+b$. This is well defined because $[\delta+b,r]=\delta(r)$ and $(\delta+b)^p=\delta^p+b^p=b^p$. Both sides are free of rank $p^2$ over $R^\delta[b]$, so it suffices to check surjectivity on fibers at maximal ideals, by Nakayama's lemma. Over an algebraically closed field $L$, the fiber of $V$ is $L[X]/(X^p-\alpha)=L[y]/(y^p)$ with $y=X-\alpha^{1/p}$, and $\delta$ acts as $\frac{d}{dy}$. Any nonzero subspace stable under $\frac{d}{dy}$ contains $1$, and then, being stable under multiplication by $y$, it is everything. So $L[y]/(y^p)$ is a simple module, and by Burnside's theorem the operators $y$ and $\frac{d}{dy}+\beta$ generate $\End_L(L[y]/(y^p))$. Hence $A\otimes R^\delta[b]\cong\End_{R^\delta[b]}(V)$. Since $R^\delta[b]$ is free of rank $p$ over $R^\delta[t^p]$, it is faithfully flat, and $A$ is Azumaya.
\end{proof}

Without a slice, we assume that $\delta$ is restricted. The Azumaya locus is then determined over an arbitrary base.

\begin{proposition}\label{YAMGWPLb}
Suppose that $\delta^p=c\delta$ for some $c\in R^\delta$. Put $z=t^p-ct$, and let $\fc\subseteq R^\delta$ be the ideal generated by the elements $\delta(a)^p$, $a\in R$. Then $R^\delta[z]$ is a central polynomial subring of $A$, and $A=\bigoplus_{j<p}R[z]t^j$. For $\fP\in\Spec R^\delta[z]$, the localization $A_\fP$ is an Azumaya algebra over $R^\delta[z]_\fP$ if and only if $\fc\not\subseteq\fP$, and then it has rank $p^2$.
\end{proposition}

\begin{proof}
For $r\in R$, $[z,r]=\delta^p(r)-c\delta(r)=0$, and $[z,t]=-[c,t]t=\delta(c)t=0$, so $z$ is central. Elements of $R^\delta$ commute with $R$ and with $t$. Division by the monic polynomial $t^p-ct-z$ shows that $A=\bigoplus_{j<p}R[z]t^j$, where $R[z]$ is a polynomial ring.

Suppose first $\fc\not\subseteq\fP$, and choose $a\in R$ with $g=\delta(a)$ such that $g^p\notin\fP$. Inverting $g^p\in R^\delta$ inverts $g$. In $A_g=R_g[t;\delta]$ put $\partial=g^{-1}\delta$ and $s=g^{-1}t$, so that $[s,a]=g^{-1}\delta(a)=1$. By induction, $s^p=g^{-p}t^p+(\text{terms of degree}<p\text{ in }t)$, so $y=s^p-g^{-p}z$ has degree less than $p$ in $t$. Write $y=\sum_{j<p}r_js^j$ with $r_j\in R_g$. Since $\operatorname{ad}(s)^p=\operatorname{ad}(s^p)$, we get $[s^p,a]=\operatorname{ad}(s)^{p-1}(1)=0$. Also $[g^{-p}z,a]=0$. Hence $0=[y,a]=\sum_jjr_js^{j-1}$, so $r_j=0$ for $0<j<p$ and $y=r_0\in R_g$. Consider the representation of $A_g$ on $R_g$ in which $r$ acts by multiplication and $t$ by $\delta$. In it $z$ acts by $\delta^p-c\delta=0$ and $s$ acts by $\partial$, so $\partial^p$ is multiplication by $r_0$. Evaluating at $1$ gives $r_0=\partial^p(1)=0$. Hence $\partial^p=0$, $\partial(a)=1$, and $A_g=R_g[s;\partial]$. By Proposition \ref{YAM32yN2}, $A_g$ is Azumaya of rank $p^2$ over $\ker(\partial)[s^p]=R^\delta_{g^p}[g^{-p}z]=R^\delta_{g^p}[z]$. Thus $A_\fP$ is Azumaya of rank $p^2$.

Conversely, suppose that $\fc\subseteq\fP$, and let $\mathfrak q=\fP\cap R^\delta$. Since $R^p\subseteq R^\delta$, the set $P=\{r\in R:r^p\in\mathfrak q\}$ is the unique prime of $R$ above $\mathfrak q$, and the field of fractions of $R/P$ is purely inseparable over that of $R^\delta/\mathfrak q$. Let $L$ be an algebraic closure of the residue field of $\fP$. The embedding of $R^\delta/\mathfrak q$ in $L$ extends to $R/P$. For every $a\in R$, $\delta(a)^p\in\fc\subseteq\mathfrak q$, hence $\delta(a)\in P$. Choose $\lambda\in L$ with $\lambda^p-\bar c\lambda=\bar z$. Then $r\mapsto\bar r$ and $t\mapsto\lambda$ define a one-dimensional representation of $A\otimes_{R^\delta[z]}L$, because $\lambda\bar r-\bar r\lambda=0=\overline{\delta(r)}$. On the other hand, $A\otimes_{R^\delta[z]}L=\bigoplus_{j<p}(R\otimes_{R^\delta}L)t^j$ has dimension at least $p\geq2$, since $R\otimes_{R^\delta}L\neq0$ because $P$ lies over $\mathfrak q$. If $A_\fP$ were Azumaya, $A\otimes_{R^\delta[z]}L$ would be a matrix algebra of degree at least two over $L$, which has no one-dimensional representation.
\end{proof}

The proof uses no finiteness hypothesis. The ground field, if any, need not be perfect, and the geometric fibers $R\otimes_{R^\delta}L$ may be nonreduced. Without further assumptions, the center of $A$ can be larger than $R^\delta[z]$. For instance, if $R=R_1\times R_2$ and $\delta$ vanishes on $R_2$, then $Z(A)$ contains $0\times R_2[t]$. The proposition therefore describes the Azumaya locus of $A$ over $R^\delta[z]$. For domains, the next theorem identifies $R^\delta[z]$ with the center.

\begin{proposition}\label{YAM5z7z5}
Let $\kk$ be a field of characteristic $p>0$, let $R$ be a finitely generated commutative $\kk$-algebra which is a domain, and let $\delta\in\Der_\kk(R)$ be nonzero with $\delta^p=c\delta$ for some $c\in R$. Put $z=t^p-ct$, and let $\fc\subseteq R^\delta$ be the ideal generated by the elements $\delta(a)^p$, $a\in R$. Then:
\begin{enumerate}
\item $c\in R^\delta$, and $Z(A)=R^\delta[z]$, a polynomial ring over $R^\delta$.
\item $R^\delta$ is a finitely generated $\kk$-algebra, and $R$ is a finite $R^\delta$-module.
\item for $\fP\in\Spec R^\delta[z]$, $A$ is Azumaya at $\fP$ if and only if $\fc\not\subseteq\fP$, and then of rank $p^2$.
\end{enumerate}
Equivalently, since $\Spec R\to\Spec R^\delta$ is a homeomorphism, the Azumaya locus of $A$ is the inverse image in $\Spec R^\delta[z]$ of the open set of $\Spec R$ where $\delta$ does not vanish.
\end{proposition}

\begin{proof}
(1) Since $\delta$ commutes with $\delta^p=c\delta$, we have $0=[\delta,c\delta]=\delta(c)\delta$. As $R$ is a domain and $\delta\neq0$, $\delta(c)=0$. By Proposition \ref{YAMGWPLb}, $z$ is central and $A=\bigoplus_{j<p}R[z]t^j$. Let $f=\sum_{j<p}a_j(z)t^j$ be central, and let $j_0$ be the largest index with $j_0>0$ and $a_{j_0}\neq0$, if any. For $r$ with $\delta(r)\neq0$, \eqref{YAMx234f} shows that the coefficient of $t^{j_0-1}$ in $[f,r]$ is $j_0a_{j_0}(z)\delta(r)\neq0$, a contradiction. So $f\in R[z]$, and commuting with $t$ gives $f\in R^\delta[z]$.

(2) Let $r_1,\dots,r_m$ generate $R$ over $\kk$. The subalgebra $\kk[R^p]=\kk[r_1^p,\dots,r_m^p]$ is contained in $R^\delta$, because $\delta(r^p)=pr^{p-1}\delta(r)=0$ and $\delta(\kk)=0$. It is a finitely generated $\kk$-algebra over which $R$ is spanned by the monomials $r^\alpha$ with all $\alpha_i<p$. Hence $R$ is a finite module over the noetherian ring $\kk[R^p]$, the submodule $R^\delta$ is finite too, and $R^\delta$ is finitely generated over $\kk$. Since $R^p\subseteq R^\delta$, every prime of $R^\delta$ has a unique prime of $R$ above it, and $\Spec R\to\Spec R^\delta$ is a homeomorphism.

(3) By (1), $Z(A)=R^\delta[z]$, so this is Proposition \ref{YAMGWPLb}.
\end{proof}

\begin{proof}[\normalfont\bfseries Proof of Theorem \ref{YAMWAPaF}]
This is Proposition \ref{YAM5z7z5}.
\end{proof}

Where $g=\delta(a)$ is invertible, the proof of Proposition \ref{YAMGWPLb} shows that $g^{-p}z$ is the $p$-th power of the slice coordinate $s=g^{-1}t$. If $R$ and $\delta$ are graded, then $c$ is homogeneous of degree $(p-1)\gamma$ whenever it is nonzero, $z$ is homogeneous of degree $p\gamma$, and the Azumaya locus is stable under the grading.

\begin{example}
Let $R=\kk[x]$ and $\delta=x\frac{d}{dx}$. Then $\delta(x^k)=kx^k$, so $\delta^p=\delta$, $R^\delta=\kk[x^p]$ and $Z(A)=\kk[x^p,t^p-t]$. Here $\fc=(x^p)$, so the Azumaya locus is $x^p\neq0$. Over the Artin--Schreier extension $b^p-b=t^p-t$, the representation $t\mapsto\delta+b$ on $\kk[x^{\pm1}]$ splits $A[x^{-1}]$. At $x^p=0$ the fibers have one-dimensional representations.
\end{example}

In the next example, the non-Azumaya locus has codimension two, and $R$ is not locally free over $R^\delta$.

\begin{example}\label{YAM6Qp59}
Let $R=\kk[u,v]$ and $\delta=u\frac{\partial}{\partial u}-v\frac{\partial}{\partial v}$. Then $\delta(u^av^b)=(a-b)u^av^b$, so $\delta^p=\delta$, and $R^\delta$ is spanned by the monomials with $a\equiv b$ modulo $p$. Hence $R^\delta=\kk[u^p,v^p,uv]\cong\kk[X,Y,W]/(W^p-XY)$ and $\fc=(u^p,v^p)R^\delta$. By Proposition \ref{YAM5z7z5}, the non-Azumaya locus is $V(\fc R^\delta[z])$, of codimension two in $\Spec R^\delta[z]$. The generic rank of $R$ over $R^\delta$ is $p$, but the fiber $R/(u^p,v^p,uv)$ at the singular point of $\Spec R^\delta$ has basis $1,u^i,v^i$ with $0<i<p$, of dimension $2p-1$. In contrast with Section \ref{YAMp7eC6}, the non-Azumaya locus need not be a divisor.
\end{example}

The restricted hypothesis is used to identify the center and the Azumaya locus. It is not needed for finiteness over the center.

\begin{proposition}
Let $R$ be a finitely generated commutative algebra over a field $\kk$ of characteristic $p>0$, and let $\delta\in\Der_\kk(R)$. There are $m\geq1$ and $a_0,\dots,a_{m-1}\in R^\delta$ such that $z=t^{p^m}+\sum_{i<m}a_it^{p^i}$ is central in $A$. Moreover $A=\bigoplus_{j<p^m}R[z]t^j$, and $A$ is a finite module over the central subring $R^\delta[z]$.
\end{proposition}

\begin{proof}
The proof of Proposition \ref{YAM5z7z5}(2) does not use that $R$ is a domain. Hence $R^\delta$ is a finitely generated $\kk$-algebra and $R$ is a finite $R^\delta$-module, so $\End_{R^\delta}(R)$ is a finite module over the noetherian ring $R^\delta$. By the Leibniz rule, each $\delta^{p^i}$ is $R^\delta$-linear. The chain of submodules $M_j=\sum_{i\leq j}R^\delta\,\delta^{p^i}$ of $\End_{R^\delta}(R)$ stabilizes, so there is $m\geq1$ with $\delta^{p^m}\in M_{m-1}$, that is, $\delta^{p^m}+\sum_{i<m}a_i\delta^{p^i}=0$ with $a_i\in R^\delta$. Since $\operatorname{ad}(t)^{p^i}=\operatorname{ad}(t^{p^i})$ and the $a_i$ commute with $R$, we get $[z,r]=0$ for $r\in R$. Also $[a_it^{p^i},t]=-\delta(a_i)t^{p^i}=0$, so $z$ is central. Division by $z$, which is monic of degree $p^m$ in $t$, gives $A=\bigoplus_{j<p^m}R[z]t^j$. Since $R$ is finite over $R^\delta$, $A$ is finite over $R^\delta[z]$, which is central because $R^\delta$ commutes with $R$ and $t$.
\end{proof}

If $\delta^p=c\delta$ with $c\in R^\delta$, one can take $m=1$, and $z$ is the element of Proposition \ref{YAMGWPLb}. In general $m=1$ is not enough. The derivation $\delta=\frac{\partial}{\partial x}+y\frac{\partial}{\partial y}$ of $\kk[x,y]$ satisfies $\delta^p=y\frac{\partial}{\partial y}$, which is not of the form $c\delta$ with $c\in R$, since $\delta^p(x)=0$. But $\delta^{p^2}=\delta^p$, so $t^{p^2}-t^p$ is central. This is the mechanism of $p$-polynomials \cite{Jacobson}.

\bibliographystyle{amsplain}
\bibliography{references}
\end{document}